\documentclass[11pt,a4paper]{article}

\usepackage[T1]{fontenc}
\usepackage[utf8]{inputenc}
\usepackage{lmodern}
\usepackage[a4paper,left=2.2cm,right=2.2cm,top=2.4cm,bottom=2.4cm]{geometry}
\usepackage{microtype}
\usepackage{amsmath,amssymb,amsthm,mathtools}
\usepackage{booktabs}
\usepackage{array}
\usepackage{enumitem}
\usepackage{xcolor}
\usepackage{hyperref}

\definecolor{citeblue}{RGB}{0,32,160}
\hypersetup{
  colorlinks=true,
  linkcolor=citeblue,
  citecolor=citeblue,
  urlcolor=citeblue,
  pdftitle={Longest cycles and equality in the local Jung bound},
  pdfsubject={Extremal Graph Theory; Longest Cycles; Jung's Conjecture; Bondy's Conjecture; Voss's Conjecture; Degree Sums},
  pdfkeywords={longest cycles, circumference, Jung's conjecture, Bondy's conjecture, k-triple system, Voss's conjecture, Fan's conjecture, degree sums}
}

\allowdisplaybreaks
\newtheorem{theorem}{Theorem}[section]
\newtheorem{lemma}[theorem]{Lemma}
\newtheorem{definition}[theorem]{Definition}
\newtheorem{proposition}[theorem]{Proposition}
\newtheorem{corollary}[theorem]{Corollary}
\newtheorem{conjecture}{Conjecture}
\newtheorem{problem}{Problem}
\newtheorem{claim}{Claim}
\makeatletter
\@addtoreset{claim}{theorem}
\makeatother

\theoremstyle{remark}

\DeclareMathOperator{\len}{len}

\title{Longest cycles and equality in the local Jung bound}

\author{Jinze Hu\thanks{Email: \texttt{hujinze@fzu.edu.cn}}\qquad\quad Zhen Liu\thanks{Email: \texttt{1552580575@qq.com}}\\[6pt]
{\normalsize Center for Discrete Mathematics, Fuzhou University,}\\
{\normalsize Fujian, 350003, China}}
\date{}

\begin{document}
\maketitle

\vspace{-1.8em}

\begin{abstract}
We prove the local form of Jung's circumference conjecture posed by Ma, Ning, and Zhao and characterize all cases of equality. Let $C$ be a cycle in a graph $G$ and let $H$ be a component of $G-V(C)$. Suppose that $C$ is locally longest with respect to $H$ and that every vertex of $H$ has a $k$-fan to $C$, where $k\ge2$. If $H$ contains a path on at least $k-1$ vertices, then $|C|\ge k(d-k+2)$, where $d=\min_{v\in V(H)}d_G(v)$.

This also answers the second local question of Ma, Ning, and Zhao and yields both Jung's global bound and the minimum-degree version of Bondy's 1980 conjecture. For each admissible order and minimum degree, we determine the sharp bound on the order of a path outside a longest cycle and, when this bound is positive, the least connectivity guaranteeing it. We settle Voss's conjecture for all parameter pairs, remove a degree restriction in a result on Fan's conjecture, and classify ten degree-sum variants proposed by Nikoghosyan. Finally, in every non-Hamiltonian $2$-connected graph $G$, we find a longest path whose ends form an independent triple with a vertex of minimum degree, giving the sharp bound $\sigma_3(G)\le c(G)+\delta(G)$, where $\sigma_3(G)$ is the minimum degree sum of an independent triple and $c(G)$ is the circumference.
\end{abstract}

\section{Introduction}\label{sec:intro}

Dirac~\cite{Dirac1952} proved that every graph $G$ of order $n\ge3$ with minimum degree $\delta(G)\ge n/2$ has a Hamilton cycle and that every $2$-connected graph $G$ has circumference $c(G)\ge\min\{|V(G)|,2\delta(G)\}$. Nash-Williams~\cite{NashWilliams1971} proved that if $G$ is a $2$-connected graph of order $n$ with $\delta(G)\ge(n+2)/3$, then every longest cycle $C$ of $G$ is \emph{dominating}, that is, $G-V(C)$ is edgeless. For surveys of Dirac-type and Ore-type results, see~\cite{Gould2014,KO2014,Li2013}.

In a $k$-connected graph, the coefficient $2$ in Dirac's circumference bound cannot in general be replaced by $k$. For $n>2k$ and $k\ge2$, every longest cycle of $K_{k,n-k}$ has length $2k$ and leaves only isolated vertices. This motivates a condition on the longest path outside the cycle. Write $p(F)$ for the maximum order of a path in $F$, with $p(\varnothing)=0$. Following~\cite{BKMS2008,MaNingZhao2026}, we refer to the next statement as Jung's conjecture.

\begin{conjecture}[Jung]\label{conj:jung}
Let $k\ge 2$ be an integer, and let $G$ be a $k$-connected graph with minimum degree $\delta$. If $C$ is a longest cycle of $G$ and $p(G-V(C))\ge k-1$, then $|C|\ge k(\delta-k+2)$.
\end{conjecture}

In 2001, Jung~\cite[Theorem~4, pp.~59--60]{Jung2001} announced a stronger global result due to Min Aung and Jung. Their statement asserts that under the hypotheses of Conjecture~\ref{conj:jung} there are distinct vertices $u_1,\ldots,u_{k-1}$ outside $C$ such that
\[
 |C|\ge 2d_G(u_1)+\sum_{i=2}^{k-1}d_G(u_i)-k(k-2)\ge k(\delta-k+2).
\]
Jung counts edges in a path, so $L(G-C)\ge k-2$ in his notation means $p(G-V(C))\ge k-1$. His notes outline the proof but omit several estimates. We have not found a complete published proof of this stronger bound. Bauer, Kahl, McGuire, and Schmeichel~\cite[Conjecture~1.3, p.~296]{BKMS2008} cited these notes and described the minimum-degree statement as open.

The case $k=2$ of Conjecture~\ref{conj:jung} follows from Dirac's circumference theorem. Fraisse and Jung~\cite{FraisseJung1989} proved the case $k=3$. The cases $4\le k\le6$ follow from a theorem of Jung~\cite{Jung1990} (see also Vumar and Jung~\cite[Theorem~2(i)]{VumarJung2005}).

The minimum-degree version of Bondy's 1980 conjecture~\cite{Bondy1980} includes the theorems of Dirac and Nash-Williams for $k=1$ and $k=2$, respectively.\footnote{Bondy's original degree-sum hypothesis is $\sigma_{k+1}(G)\ge n+k(k-1)$, with the same conclusion $p(G-V(C))\le k-1$. Here $\sigma_j(G)$ is the minimum degree sum of an independent $j$-set, or $+\infty$ if no such set exists. The ten variants in Table~\ref{tab:niko} are due to Nikoghosyan~\cite{Nikoghosyan2023}.}

\begin{conjecture}[Bondy~\cite{Bondy1980}, minimum-degree version]\label{conj:bondy}
Let $k\ge 1$ be an integer, and let $G$ be a $k$-connected graph on $n$ vertices. If $\delta(G)\ge \frac{n+k(k-1)}{k+1}$, then every longest cycle $C$ of $G$ satisfies $p(G-V(C))\le k-1$.
\end{conjecture}

Bondy~\cite{Bondy1980} verified a special case under strong connectivity assumptions on $G-V(C)$. Zhang~\cite{Zhang1988} proved Conjecture~\ref{conj:bondy} for claw-free graphs. For the case $k=3$, see~\cite{OTY2009}.

Ma, Ning, and Zhao~\cite{MaNingZhao2026} studied both conjectures locally. Let $C$ be a cycle in $G$ and $H$ a component of $G-V(C)$. We call $C$ \emph{locally longest with respect to $H$} if every path between distinct vertices of $C$ whose nonempty interior lies in $H$ is at most as long as either corresponding arc of $C$. A \emph{$k$-fan} from $u\in V(H)$ to $C$ consists of $k$ paths from $u$ to distinct vertices of $C$ sharing only $u$. Stopping each path at its first contact with $C$ keeps its interior in $H$. If every $u\in V(H)$ has such a fan, we say that $H$ is \emph{locally $k$-connected to $C$}. Write $\delta_G(H)=\min_{u\in V(H)}d_G(u)$.

\begin{definition}\label{def:ktriple}
Let $k\ge2$, let $C$ be a cycle of $G$ and let $H$ be a component of $G-V(C)$. We call $(G,C,H)$ a \emph{$k$-triple} if $C$ is locally longest with respect to $H$ and $H$ is locally $k$-connected to $C$.
\end{definition}

Ma, Ning, and Zhao~\cite{MaNingZhao2026} proved that a $k$-triple with $p(H)\ge k-1$ satisfies $|C|\ge k(\delta_G(H)-k+2)$ if $\delta_G(H)\ge6k$. They also proved $p(H)\le k-1$ if $\delta_G(H)\ge(n+k(k-1))/(k+1)$ and $n=|V(G)|\ge5k^2+7k$. They posed the following two problems~\cite[Section~7.3]{MaNingZhao2026}.

\begin{problem}[Ma, Ning, and Zhao~\cite{MaNingZhao2026}]\label{prob:mnz1}
Let $k\ge 2$. Let $C$ be a cycle of length $c$ in a $2$-connected graph $G$, and let $H$ be a component of $G-V(C)$. Suppose that $C$ is locally longest with respect to $H$ and that $H$ is locally $k$-connected to $C$. If $p(H)\ge k-1$, then $c\ge k(\delta_G(H)-k+2)$.
\end{problem}

\begin{problem}[Ma, Ning, and Zhao~\cite{MaNingZhao2026}]\label{prob:mnz2}
Let $k\ge 2$. Let $G$ be a $2$-connected graph on $n$ vertices and let $C$ be a longest cycle of $G$. Let $H$ be a component of $G-V(C)$ that is locally $k$-connected to $C$. If $\delta(G)\ge \frac{n+k(k-1)}{k+1}$, then $p(H)\le k-1$.
\end{problem}

\begin{proposition}[Ma, Ning, and Zhao~\cite{MaNingZhao2026}]\label{prop:mnz-implications}
Problem~\ref{prob:mnz1} implies Problem~\ref{prob:mnz2} and Conjecture~\ref{conj:jung}. Moreover, Problem~\ref{prob:mnz2} implies Conjecture~\ref{conj:bondy}.
\end{proposition}

Mazur~\cite{Mazur2026} has given a candidate proof of Conjecture~\ref{conj:bondy} for all $n$, with a Lean formalization.

\medskip

Our main theorem proves the minimum-degree bound for a prescribed component outside a locally longest cycle and characterizes equality. This answers Problem~\ref{prob:mnz1}. We may work with arbitrary $k$-triples, since the fan condition ensures that $G[V(C)\cup V(H)]$ is $2$-connected.

\begin{theorem}\label{thm:local-jung}
Let $(G,C,H)$ be a $k$-triple with $p(H)\ge k-1$. Put $d=\delta_G(H)$ and $D=d-k+2$. Then $|C|\ge kD$. Equality holds if and only if $d\ge 2k-2$ and there is a set $T\subseteq V(C)$ of size $t\in\{k,D\}$ such that
\[
H\cong K_{d-t+1}, \qquad N_C(u)=T\quad\text{for all }u\in V(H),
\]
and all $t$ arcs of $C$ between consecutive vertices of $T$ have length $d-t+2$.
\end{theorem}

By Proposition~\ref{prop:mnz-implications}, Theorem~\ref{thm:local-jung} also answers Problem~\ref{prob:mnz2} and proves Conjectures~\ref{conj:jung} and~\ref{conj:bondy}. To see what happens at equality in Conjecture~\ref{conj:jung}, let $C$ be a longest cycle in a $k$-connected graph $G$, where $k\ge2$. Since $|C|\ge\delta(G)+1>k$, the fan lemma gives a $k$-triple $(G,C,H)$ for every component $H$ of $G-V(C)$. If $p(H)\ge k-1$, then $|C|\ge k(\delta_G(H)-k+2)\ge k(\delta(G)-k+2)$. Equality in the global bound thus forces $\delta_G(H)=\delta(G)$ and equality in Theorem~\ref{thm:local-jung} for every such $H$. We write $\vee$ for the graph join and $jF$ for the disjoint union of $j$ copies of $F$.

\begin{corollary}\label{thm:global-jung}
Let $k\ge 2$, let $G$ be a $k$-connected graph with minimum degree $\delta=\delta(G)$, and let $C$ be a longest cycle of $G$ with $p(G-V(C))\ge k-1$. Write $D=\delta-k+2$. Then $|C|\ge kD$, and equality $|C|=kD$ holds only if $\delta\ge 2k-2$ and every component $H$ of $G-V(C)$ with $p(H)\ge k-1$ satisfies the equality conditions of Theorem~\ref{thm:local-jung} with $d=\delta$ (so every vertex of $H$ has degree $\delta$ in $G$). For $\delta\ge2k-2$, both $t=k$ and $t=D$ are realized by $K_t\vee ((t+1)K_{\delta-t+1})$.
\end{corollary}

Indeed, suppose $\delta\ge2k-2$. For $t\in\{k,D\}$ put $a=\delta-t+1\ge k-1$. The graph $K_t\vee((t+1)K_a)$ has connectivity $t\ge k$ and minimum degree $\delta$. Any cycle meets at most $t$ outer cliques, and traversing $t$ of them in full through the central clique gives a longest cycle of length $t(a+1)=kD$ leaving a copy of $K_a$. Corollary~\ref{thm:global-jung} describes the components with path order at least $k-1$ and allows other components as well. Under the hypotheses of Corollary~\ref{thm:global-jung}, the bound is strict whenever $k\le\delta<2k-2$.

\medskip

Put $F_d(j)=(j+1)d-j(j-1)$. Bondy's minimum-degree condition $d\ge(n+k(k-1))/(k+1)$ is equivalent to $n\le F_d(k)$. Call a triple $(k,n,d)$ of integers \emph{admissible} if $n\ge3$, $1\le k\le d<n$ and $n\le F_d(k)$. A pair $(n,d)$ is \emph{admissible} if some $k$ makes $(k,n,d)$ admissible.

For an admissible triple with $n=|V(G)|$ and $d=\delta(G)$, Nikoghosyan~\cite[Theorem~E]{Nikoghosyan2023} showed that if $\kappa(G)\ge\min\{k,d-k+1\}$, then every generalized cycle outside a longest cycle has order at most $\min\{k-1,d-k\}$. Here single vertices and single edges count as cycles of orders one and two. We bound the order of every \emph{path} outside a longest cycle. The bound $b(n,d)$ below is sharp globally for every admissible triple. When $b(n,d)\ge1$, it is also sharp locally, and the global connectivity threshold $b(n,d)+1$ is best possible.

\begin{theorem}\label{thm:global-bondy}
Let $(k,n,d)$ be admissible, let $m$ be the least positive integer satisfying $n\le F_d(m)$, and set $b=b(n,d)=m-1$. Equivalently,
\[
b = b(n,d) = \left\lceil \frac{d-1-\sqrt{(d+3)^2-4(n+2)}}{2} \right\rceil.
\]
Then $0\le b\le\min\{k-1,d-k\}$. If $k\ge2$ and $(G,C,H)$ is a $k$-triple with $|G|=n$ and $\delta_G(H)\ge d$, then $p(H)\le b$. Moreover, every longest cycle $C$ of an $n$-vertex graph $G$ with $\delta(G)\ge d$ and $\kappa(G)\ge b+1$ satisfies
\[
p(G-V(C))\le b.
\]
When $b=0$, the global conclusion holds without any connectivity assumption, and there is no such local triple with $H$ nonempty. The bounds are sharp in the following sense.
\begin{enumerate}[label=\textup{(\roman*)},nosep,topsep=4pt]
  \item For every admissible triple $(k,n,d)$, there exists a $k$-connected $n$-vertex graph $G^*$ with $\delta(G^*)=d$ such that $p(G^*-V(C))=b$ for every longest cycle $C$. If $b\ge1$, then $G^*-V(C)\cong K_b$ for every such $C$.
  \item For every admissible pair $(n,d)$ with $b=b(n,d)\ge 1$, there exists an $n$-vertex graph $G^-$ with $\delta(G^-)=d$ and $\kappa(G^-)=b$ such that $p(G^--V(C))=d-b+1>b$ for every longest cycle $C$.
\end{enumerate}
\end{theorem}

For $k\le3$, the bound $p(G-V(C))\le k-1$ implies that every component outside $C$ has order at most $k-1$. For each $k\ge4$ and $h\ge k$, Proposition~\ref{prop:large-tree} gives a graph $G$ with $|G|=F_{\delta(G)}(k)$ and $\kappa(G)=\delta(G)-1\ge k$ in which some longest cycle leaves a tree $T$ of order $h$ with $p(T)=k-1$.

\medskip

Next, we address two classical circumference conjectures of Voss~\cite{Voss1991} and Fan~\cite{Fan1990} studied in~\cite{MaNingZhao2026}. Following Veldman~\cite{Veldman1983}, a cycle $C$ in $G$ is a \emph{$D_\ell$-cycle} if every component of $G-V(C)$ has order less than $\ell$. In 1991, Voss~\cite[p.~151]{Voss1991} posed the following conjecture.

\begin{conjecture}[Voss~\cite{Voss1991}]\label{conj:voss}
Let $k\ge 2$ and $r\ge 2k$ be integers. If $G$ is a $k$-connected graph with $\delta(G)\ge r$, then every longest cycle of $G$ is either a $D_{k-1}$-cycle or has length at least $k(r-k+2)$.
\end{conjecture}

Conjecture~\ref{conj:voss} holds for $2\le k\le 4$~\cite[p.~151]{Voss1991}, whereas Ma, Ning, and Zhao~\cite[Theorem~7.2]{MaNingZhao2026} disproved it for $k\ge 6$ at $r=2k+1$, leaving $k=5$ and general $(k,r)$ open. We settle Conjecture~\ref{conj:voss} completely for all pairs $(k,r)$.

\begin{theorem}\label{thm:voss}
Let $k\ge 2$ and $r\ge 2k$ be integers. The assertion that every longest cycle of a $k$-connected graph $G$ with $\delta(G)\ge r$ leaving a component of order at least $k-1$ has length at least $k(r-k+2)$ holds for all such graphs $G$ if and only if
\[
k\le 4 \qquad \text{or} \qquad (k,r)\in\{(5,10),(5,11)\}.
\]
\end{theorem}

In a related direction, Fan~\cite{Fan1990} proposed the following average-degree circumference conjecture in 1990.

\begin{conjecture}[Fan~\cite{Fan1990}]\label{conj:fan}
Let $k\ge 2$ be an integer, and let $(G,C,H)$ be a $k$-triple such that $|H|\ge k-1$ and the average degree of $H$ in $G$ is $r=\frac{1}{|H|}\sum_{v\in V(H)} d_G(v)$. Then $|C|\ge k(r-k+2)$.
\end{conjecture}

Fan~\cite{Fan1990} proved Conjecture~\ref{conj:fan} for $2\le k\le 4$, while Nagayama~\cite{Nagayama2003} showed that it fails in general for $k\ge 5$. Ma, Ning, and Zhao~\cite[Theorem~7.1]{MaNingZhao2026} established Conjecture~\ref{conj:fan} whenever $H$ is $2$-connected with $2e(H)/|H|\ge k-2$, under the side condition $r\ge 2k-1$ or $3\le r\le 2k-4$. We remove this restriction on $r$ altogether.

\begin{theorem}\label{thm:fan-avg}
Let $k\ge 2$, and let $(G,C,H)$ be a $k$-triple in which $H$ is $2$-connected. Write $\alpha=2e(H)/|H|$ and $r=\frac{1}{|H|}\sum_{v\in V(H)} d_G(v)$. If $\alpha\ge k-2$, then $|C|\ge k(r-k+2)$.
\end{theorem}

\medskip

Finally, we turn to degree-sum conditions. For $j\ge 1$, let $\sigma_j(G)$ denote the minimum degree sum in $G$ over all independent $j$-sets, with $\sigma_j(G)=+\infty$ if none exists. In any non-Hamiltonian $2$-connected graph $G$, Bondy's longest-path lemma~\cite{Bondy1971,Ning2013} gives $c(G)\ge \sigma_2(G)$, whereas $c(G)\ge \sigma_3(G)-3$ is guaranteed when $G$ is $3$-connected with a nondominating longest cycle~\cite{FraisseJung1989,OY2012}, yet can fail by an arbitrarily large margin in $2$-connected graphs (for instance, $K_2\vee 3K_{d-1}$ for $d\ge 4$ has $c=2d$ and $\sigma_3=3d$). We prove that P\'osa rotations applied to any given longest path in a non-Hamiltonian $2$-connected graph always produce a longest path on the same vertex set whose ends form an independent triple with a minimum-degree vertex, yielding the sharp universal bound $\sigma_3(G)\le c(G)+\delta(G)$.

\begin{theorem}\label{thm:sigma3}
Let $P$ be any longest path in a non-Hamiltonian $2$-connected graph $G$. There is a longest path on $V(P)$ whose ends, together with some vertex of minimum degree in $G$, form an independent triple. Consequently,
\[
\sigma_3(G) \le c(G) + \delta(G).
\]
Equality can occur for every pair of integers $\delta\ge2$ and $c\ge2\delta$. The vertex of minimum degree cannot always be prescribed in advance.
\end{theorem}

Nikoghosyan~\cite[Section~3]{Nikoghosyan2023} proposed ten degree-sum variants of the conjectures of Bondy and Jung. We list them in Table~\ref{tab:niko} in Section~\ref{subsec:niko}.

\begin{conjecture}[Nikoghosyan~\cite{Nikoghosyan2023}]\label{conj:niko}
Let $G$ be an $n$-vertex graph with $1\le\lambda\le\delta(G)$. Count $K_1$ and $K_2$ as generalized cycles of orders one and two, respectively, in addition to ordinary cycles. Let $C$ be a longest generalized cycle of $G$, let $c=|C|$, and let $q$ be the maximum order of a generalized cycle in $G-V(C)$, with $q=0$ when $V(C)=V(G)$. In each row of Table~\ref{tab:niko}, the connectivity bound and the additional hypothesis imply the stated conclusion.
\end{conjecture}

Using Theorem~\ref{thm:sigma3} and two families of counterexamples, we obtain the following classification.

\begin{theorem}\label{thm:niko-ten}
Let $1\le\lambda\le\delta(G)$ and let $C$ be a longest generalized cycle of $G$. The variants in Table~\ref{tab:niko} hold for all graphs satisfying their hypotheses exactly in the following ranges, whether $q$ denotes the maximum generalized cycle order in $G-V(C)$ or the maximum path order $p(G-V(C))$.
\begin{enumerate}[label=\textup{(\roman*)},nosep,topsep=4pt]
  \item $\lambda\le 2$ for Variant~1.
  \item $\lambda=1$ for Variants~2, 3, 4, and~5.
  \item $\lambda\le 3$ for Variants~6, 7, 8, 9, and~10.
\end{enumerate}
\end{theorem}

\paragraph{Organization of the paper.}
Section~\ref{sec:local} outlines the proof of Theorem~\ref{thm:local-jung}. We study the blocks of $H$ in Section~\ref{sec:block} and families of disjoint paths in Section~\ref{sec:rooted-paths}. Section~\ref{sec:proof-local} combines these arguments to prove Theorem~\ref{thm:local-jung}. We prove Theorems~\ref{thm:global-bondy}--\ref{thm:fan-avg} in Section~\ref{sec:applications} and Theorems~\ref{thm:sigma3} and~\ref{thm:niko-ten} in Section~\ref{sec:deg-sums}.

\section{Proof overview for Theorem~\ref{thm:local-jung}}\label{sec:local}

Ma, Ning, and Zhao~\cite{MaNingZhao2026} distinguish two cases according to whether $H$ contains a cycle of length at least $5k/2$. They use an average-degree theorem of Bondy and Jackson in the first case and a depth-first search tree in the second. To remove the hypothesis $\delta_G(H)\ge6k$ and determine equality, we first examine the lengths of paths joining prescribed vertices in a block of $H$. This reduces the remaining cases to a comparison between the maximum cycle order in $H$ and $k$.

Let $(G,C,H)$ be a $k$-triple with $d=\delta_G(H)$, $D=d-k+2$, and $p=p(H)\ge k-1$. When $k\le d<2k-2$, set $r=\lfloor(d+2)/2\rfloor<k$. Since $d\ge 2r-2$, we can apply the normalized result to $(G,C,H)$ as an $r$-triple. Excluding both equality cases then gives $|C|>kD$. Assuming $d\ge 2k-2$ and $|C|\le kD$, our proof divides into three regimes according to the block parameter $\lambda(B)$ defined in Section~\ref{sec:block} and the maximum cycle order $s$ of $H$ (setting $s=2$ for a tree), as summarized in Table~\ref{tab:roadmap}.

\begin{enumerate}[label=\textup{(\arabic*)},leftmargin=2em,topsep=4pt,itemsep=3pt]
  \item \emph{A block $B$ with $|B|\ge k$ and $\lambda(B)\ge k$ (Section~\ref{sec:block}).} Choose such a block maximizing $\lambda(B)$. Grouping each $v\in V(B)$ with the off-block components attached at $v$ induces cyclic runs on $C$. For each cut vertex $x$ of $H$ in $B$, choose an end-block of $H$ in the group of $x$. Among its vertices that are not cut vertices of $H$, choose $u_x$ of minimum degree in $H$. Restricting each such label $x$ to $N_C(u_x)$ preserves a matching of size $k$ and yields additional path length at run boundaries. Applying Fan's path theorem (Theorem~\ref{thm:fan-path}) to a $2$-connected formal graph on $B$ and consecutive run representatives forces $|C|=kD$, $H=B$, and the extremal structure of Theorem~\ref{thm:local-jung} (Lemma~\ref{lem:block-large-lambda}). Together with the case $H\cong K_1$, this settles $k=2$ and allows us to assume for $k\ge 3$ that $\lambda(B)<k$ whenever $|B|\ge k$, yielding uniform subgraph sparsity $2e(F)\le (k-1)(|F|-1)$ for all $\varnothing\neq F\subseteq H$ and $s\le \max\{k-1,2k-6\}$ (Lemma~\ref{lem:sparse-H}).

  \item \emph{Small residual cycles ($s<k$; Sections~\ref{sec:rooted-paths}--\ref{sec:proof-local}).} Let $U$ be the set of tips of an optimal family of disjoint paths rooted at all vertices of a longest path of $H$. Applying the bound $|C|\ge e(U,C)+|N_C(U)|$ (Lemma~\ref{lem:attach-count}) yields the sharp general bound $|C|\ge p(d-2s+2)+d+(s-1)^2$ (Proposition~\ref{prop:path-root}), which for $s\le k-1\le p$ forces $|C|\ge kD$ with equality uniquely at $p=s=k-1$ and $t=D$.

  \item \emph{Long residual cycles ($k\le s\le 2k-6$; Sections~\ref{sec:rooted-paths}--\ref{sec:proof-local}).} Choose an optimal family of disjoint paths $P_v$ rooted at the vertices $v$ of a longest cycle $Q$ of $H$. Write $u_v$ for the other end of $P_v$ (possibly $v$), $U$ for the set of these ends and $M$ for the roots of nontrivial paths. Lemma~\ref{lem:sparse-H} and P\'osa rotations at the ends of these paths (Lemma~\ref{lem:cycle-root}) show that at most one nontrivial root $v\in M$ satisfies $d_H(u_v)>s/2$. A count using the cyclic order on $Q$ then gives $e(U,C)\ge sa$ where $a=d-s+1$. Two complementary estimates for this \emph{same} path family then meet at $a=k$. Opening $Q$ into a path gives $|C|\ge (s+1)a$ (Corollary~\ref{cor:cycle-bound}), while counting incident tips at initial gap marks gives $|C|\ge k(s/2+1)+\frac{1}{2}e(U,C)\ge k(s/2+1)+\frac{1}{2}sa$ (Lemma~\ref{lem:long-cycle-second}). Subtracting $kD=k(s+a-k+1)$ gives
  \[
  |C|-kD \;\ge\; \max\Bigl\{(s-k+1)(a-k),\; (k-s/2)(k-a)\Bigr\} \;\ge\; 0,
  \]
  forcing $a=k$ and $H\cong K_s$ with $\lambda(H)=s+1>k$, contrary to the block reduction.
\end{enumerate}

\begin{table}[htbp]
\centering
\caption{Cases in the proof of Theorem~\ref{thm:local-jung}.}\label{tab:roadmap}
\medskip
{\small
\renewcommand{\arraystretch}{1.28}
\begin{tabular}{@{}>{\raggedright\arraybackslash}p{0.36\textwidth}>{\raggedright\arraybackslash}p{0.41\textwidth}l@{}}
\toprule
\textbf{Case} & \textbf{Main argument} & \textbf{Reference} \\
\midrule
$d\ge2k-2$ and some block $B$ has $|B|\ge k$ and $\lambda(B)\ge k$ & Cyclic runs, paths in end-blocks and Fan's theorem & Lemma~\ref{lem:block-large-lambda} \\
$d\ge2k-2$, no such block and $s<k$ & Paths rooted on a longest path and Lemma~\ref{lem:attach-count} & Prop.~\ref{prop:path-root}, Sec.~\ref{sec:proof-local} \\
$d\ge2k-2$, no such block and $k\le s\le2k-6$ & Paths rooted on a longest cycle, Corollary~\ref{cor:cycle-bound} and Lemma~\ref{lem:long-cycle-second} & Lemma~\ref{lem:cycle-root}, Sec.~\ref{sec:proof-local} \\
$k\le d<2k-2$ & Apply the result for $r=\lfloor(d+2)/2\rfloor$ & Section~\ref{sec:proof-local} \\
\bottomrule
\end{tabular}}
\end{table}

\newpage
\section{Preliminaries and the block reduction}\label{sec:block}

All graphs considered are finite and simple. For a graph (or subgraph) $F$, we write $|F|:=|V(F)|$ for its order, $e(F):=|E(F)|$ for its number of edges, and $p(F)$ for the maximum order of a path in $F$, with $p(\varnothing)=0$. We measure the length of paths and cycles in edges, writing $\len(P)$ for the length of a path $P$; for a cycle $C$, its length equals its order $|C|$. We write $F_1\sqcup F_2$ and $F_1\vee F_2$ for the disjoint union and the join of disjoint graphs $F_1$ and $F_2$, respectively, and $\overline{K}_m$ for the edgeless graph of order $m$. For $u\in V(G)$ and $S\subseteq V(G)$, write $N_S(u):=N_G(u)\cap S$ and $d_S(u):=|N_S(u)|$. For a subgraph $F\subseteq G$ and $u\in V(F)$, $N_F(u)$ and $d_F(u)$ denote the neighborhood and degree of $u$ in $F$ itself. For $u\notin V(F)$, we use $N_F(u):=N_{V(F)}(u)$ and $d_F(u):=|N_F(u)|$. Given a cycle $C$ of $G$ and a component $H$ of $G-V(C)$, we write
\[
c:=|C|, \qquad d:=\delta_G(H)=\min_{v\in V(H)} d_G(v), \qquad p:=p(H).
\]
For disjoint vertex sets $U,W$, let $e(U,W)$ count the $G$-edges between them. For $U\subseteq V(H)$, let $N_C(U)=\bigcup_{u\in U}N_C(u)$. In these expressions, a subgraph may stand for its vertex set, so $e(U,C)=\sum_{u\in U}d_C(u)$ and $N_C(H)=N_C(V(H))$.

A \emph{block} of a graph $H$ is a maximal connected subgraph of $H$ without a cut vertex of its own; a \emph{bridge} is a block of order two, while every block of order at least three is $2$-connected. An \emph{end-block} of $H$ is a block containing at most one cut vertex of $H$. For any connected graph $B$ of order at least two, we define
\[
\lambda(B) := 2 + \min_{x\neq y\in V(B)} \max\bigl\{\len(P) : P \text{ is an }(x,y)\text{-path in } B\bigr\}.
\]
Note that $\lambda(B)\ge 3$ for every connected graph $B$ of order at least two (with $\lambda(K_2)=3$ and $\lambda(B)\ge 4$ whenever $B$ is $2$-connected). Throughout this section, we rely on Fan's average-degree path theorem~\cite{Fan1990} (also stated in~\cite[Theorem~3.6]{MaNingZhao2026}).

\begin{theorem}[Fan~\cite{Fan1990}]\label{thm:fan-path}
In a $2$-connected graph $F$ of order at least three, any two distinct vertices $x,y\in V(F)$ are joined by a path in $F$ of length at least the arithmetic mean of $d_F(w)$ over all $w\in V(F)\setminus\{x,y\}$.
\end{theorem}

\paragraph{Attachments to a block, marks, and cyclic runs.}
Let $(G,C,H)$ be a $k$-triple ($k\ge 2$), and let $B$ be a block of $H$ of order at least two. Every component of $H-V(B)$ attaches to only one vertex of $B$, since a path outside $B$ between two distinct vertices of $B$ would enlarge the block $B$. Group each vertex $v\in V(B)$ together with all components of $H-V(B)$ attached at $v$; these $|B|$ connected subgraphs partition $V(H)$, and the group of $v$ meets $B$ only at $v$. Note that if $v\in V(B)$ is not a cut vertex of $H$, its group is simply $\{v\}$. Give a vertex $a\in V(C)$ the \emph{label} $v$ if $a$ has at least one neighbor in the group of $v$, and call any vertex of $C$ carrying at least one label a \emph{mark}. Distinct labels at two marks give routes in $H$ to distinct vertices of $B$ through vertex-disjoint groups.

There is a matching of size $\min\{k,|B|\}$ between labels in $V(B)$ and marks on $C$. Indeed, in $G[V(H)\cup V(C)]$, any vertex set of size strictly smaller than $\min\{k,|B|\}$ misses some vertex $v\in V(B)$ as well as at least one path of $v$'s $k$-fan to $C$, so it cannot separate $V(B)$ from $V(C)$. Applying Menger's theorem gives $\min\{k,|B|\}$ pairwise vertex-disjoint paths from $V(B)$ to $V(C)$ in $G[V(H)\cup V(C)]$, and trimming each path to its last visit to $B$ before its first contact with $C$ routes each path through a distinct group to a distinct mark.

List the marks in cyclic order around $C$. Merge consecutive marks whose label sets are equal singletons into maximal \emph{runs} (we call a run in which every mark carries the same single label $\{v\}$ a \emph{single-label run}), while keeping every mark with two or more labels as a run of size one. Write $t$ for the number of runs and $z$ for the number of discarded marks when one representative mark is retained per run (so there are $t+z$ marks in total). Since every run of size greater than one is a single-label run, any matching between labels and marks uses at most one mark per run; hence $t\ge \min\{k,|B|\}\ge 2$. Because $C$ is locally longest with respect to the connected subgraph $H$, no two marks are adjacent on $C$, so each of the $z$ gaps inside runs has length at least two. On each of the $t$ boundaries between consecutive runs (as $t\ge 2$), the two boundary marks do not carry the same singleton label set and therefore admit distinct labels in $V(B)$, routing through disjoint groups and a longest connecting path in $B$ to force a boundary gap on $C$ of length at least $\lambda(B)$. Crucially, all of these observations remain valid when some labels are deleted from marks (discarding marks left with no labels), provided a matching of size $\min\{k,|B|\}$ is retained.

\medskip

In the remainder of this section, we assume the normalized degree bound $d\ge 2k-2$ (so $D:=d-k+2\ge k$) and assume that $c\le kD$.

\begin{lemma}\label{lem:block-large-lambda}
Let $(G,C,H)$ be a $k$-triple with $k\ge 2$, $p\ge k-1$, $d\ge 2k-2$, and $c\le kD$, where $D=d-k+2$. If some block $B$ of $H$ of order at least $k$ satisfies $\lambda(B)\ge k$, then $c=kD$ and the equality description in Theorem~\ref{thm:local-jung} holds.
\end{lemma}

\begin{proof}
Among all blocks of $H$ of order at least $k$, choose $B$ maximizing $\lambda:=\lambda(B)$, and put $b:=|B|\ge k$. As $t\ge \min\{k,b\}=k$, the $t$ boundary gaps of length at least $\lambda$ yield $k\lambda\le t\lambda\le c\le kD$, so $k\le \lambda\le D$ (and $\lambda\ge 3$ always).

For each cut vertex $x$ of $H$ belonging to $B$, choose an end-block $E$ of $H$ contained in $x$'s group, and let $y$ be the cut vertex of $H$ in $E$ (possibly $y=x$). Choose $u_x\in V(E)\setminus\{y\}$ minimizing $r_x:=d_E(u_x)=d_H(u_x)$. We claim that $r_x\le \lambda-2$. This is immediate if $|E|<k$ (giving $r_x\le |E|-1\le k-2\le \lambda-2$) or if $E$ is a bridge (giving $r_x=1\le 3-2\le \lambda-2$). Otherwise $E$ is a $2$-connected block of order $|E|\ge \max\{k,3\}$, and Theorem~\ref{thm:fan-path} gives a path of length at least $r_x$ between any two distinct vertices of $E$: indeed, the only possible deficit below $r_x$ in the degree average over $E$ comes from $y$ (where $d_E(y)\ge 2$) and is at most $\max\{0,r_x-2\}/(|E|-2)<1$, so integrality of path lengths suffices. Hence $\lambda(E)\ge r_x+2$, and the maximality of $\lambda=\lambda(B)$ gives $r_x\le \lambda-2$. Now construct a route inside $x$'s group by going from $x$ to $y$, stopping upon first reaching $E$ (at $y$), and continuing from $y$ to $u_x$ inside $E$ along a path of length at least $r_x$ (given by Theorem~\ref{thm:fan-path} applied to $\{y,u_x\}$ in $E$, or the single edge when $E$ is a bridge). This $(x,u_x)$-route has length at least $r_x$ and meets $B$ only at $x$.

For each such cut vertex $x$ of $H$ in $B$, retain the label $x$ only on the mark set $A_x:=N_C(u_x)$, discarding any marks left with an empty label set. Since
\[
|A_x| = d_C(u_x) \ge d - r_x \ge d - \lambda + 2 \ge k
\]
(using $\lambda\le D=d-k+2$), a matching of size $k$ survives: keep the matched noncut vertices of $B$ fixed and reassign the matched cut vertices of $B$ greedily one by one, with at most $k-1$ marks occupied at each step. Form cyclic runs on the remaining marks, obtaining $t$ runs and $z$ discarded marks. Then
\[
k \le t \le \frac{c}{\lambda} \le \frac{kD}{\lambda} \le d-\lambda+2,
\qquad\text{since}\quad \lambda(d-\lambda+2)-kD = (\lambda-k)(D-\lambda)\ge 0.
\]
We distinguish two cases according to the value of $t$.
\begin{itemize}[leftmargin=1.8em,nosep,topsep=4pt]
  \item If $t=d-\lambda+2$, then $t\lambda=kD=c$, so all $t$ boundary gaps have length $\lambda$ and $z=0$. Any cut vertex $x$ of $H$ in $B$ would satisfy $|A_x|\ge d-\lambda+2=t$ and hence label every remaining mark. By the size-$k$ matching ($k\ge 2$), some mark carries a matched label $w\neq x$; entering $H$ through $u_x$ (label $x$) at the immediately preceding mark, following the $(u_x,x)$-route and a longest $(x,w)$-path in $B$, and exiting through $w$'s group at that mark would give a boundary gap of length at least $\lambda+r_x>\lambda$, a contradiction. Thus there are no cut vertices of $H$ in $B$ when $t=d-\lambda+2$.
  \item If $t<d-\lambda+2$, then every cut vertex $x$ of $H$ in $B$ satisfies $|A_x|>t$, so by the pigeonhole principle $A_x$ contains at least two marks in the same run---necessarily a single-label run of size at least two carrying sole label $x$---and therefore contains a discarded mark of such a run. Select one such single-label run for each cut vertex $x$.
\end{itemize}

Consider the formal graph obtained by taking one representative mark $a_1,\dots,a_t$ (in cyclic order) for each run and placing formal edges between each $a_i$ and its retained labels in $B$. For each consecutive pair $a_i,a_{i+1}$ (indices modulo $t$), let $L_i$ be the maximum length of an $(a_i,a_{i+1})$-path in this formal graph whose internal vertices all lie in $V(B)$ and that uses \emph{distinct} labels at its two ends; clearly $L_i\ge \lambda\ge 3$. The exact same label choices are available at the actual run boundary on $C$, because retained label sets are constant along every run. In $G$, replace any formal edge to a noncut vertex $v\in V(B)$ by the actual edge to $v$ (whose group is $\{v\}$), and replace each formal edge bearing a cut label $x$ by the edge from the mark in $A_x$ to $u_x$ followed by the $(u_x,x)$-route constructed above. Since these routes meet $B$ only at their respective labels and distinct groups are vertex-disjoint, every distinct-label path produces a valid path in $G$. When $t<d-\lambda+2$, at each of the two boundaries of the selected single-label run for a cut vertex $x$, the side belonging to that run is forced to use label $x$, adding at least $r_x$ edges each time; when two such selected runs are adjacent, their extra routes lie in disjoint groups and therefore add up. Writing $R:=\sum_x r_x$ over all cut vertices $x$ of $H$ in $B$ (with $R=0$ when $t=d-\lambda+2$), local maximality of $C$ gives in both cases
\[
c \;\ge\; \sum_{i=1}^t L_i + 2z + 2R.
\]

Put $\alpha:=2e(B)/b$, and let $\xi$ be the mean number of representative marks adjacent to a vertex of $B$ in the formal graph. Before run compression, each noncut vertex $v$ of $H$ in $B$ retains all $d_C(v)\ge d-d_B(v)$ of its marks, while each cut vertex $x$ retains $|A_x|\ge d-r_x$ marks (and has $d_B(x)\ge 1$). The $z$ marks discarded during compression each belonged to a single-label run and thus carried exactly one label. Summing over $V(B)$ and dividing by $b$ yields
\[
\alpha + \xi \;\ge\; d - \frac{z+R}{b}.
\]
For each $i$, adjoin $a_i$ and $a_{i+1}$, their formal edges to $B$, and the edge $a_i a_{i+1}$ to $B$. The resulting graph $F_i$ is $2$-connected, since consecutive run representatives admit distinct labels in $B$ and thus supply an ear joining distinct vertices of $B$ (forming a spanning $4$-cycle when $B\cong K_2$). Applying Theorem~\ref{thm:fan-path} to $\{a_i,a_{i+1}\}$ in $F_i$ gives a path whose length is at least the mean $\alpha + e_{\mathrm{formal}}(B,\{a_i,a_{i+1}\})/b$ of the degrees of $V(B)$ in $F_i$. Any $(a_i,a_{i+1})$-path in $F_i$ of length at least three avoids $a_i a_{i+1}$, has all internal vertices in $V(B)$, and uses distinct labels in $B$, while $L_i\ge 3$ already holds whenever that mean is at most three. Summing over $i=1,\dots,t$ therefore gives
\begin{equation}\label{eq:fan-sum}
\sum_{i=1}^t L_i \;\ge\; t\alpha + 2\xi.
\end{equation}

Combine~\eqref{eq:fan-sum} with $\sum_{i=1}^t L_i\ge t\lambda\ge tk$ using the nonnegative weights $k/t$ and $1-k/t$ (as $t\ge k$), substitute $\alpha\ge d-\xi-(z+R)/b$, and subtract $kD=k(d-k+2)$:
\[
c - kD \;\ge\; k\alpha + \frac{2k\xi}{t} + k(t-k) + 2z + 2R - kD
\;\ge\; \left(2-\frac{k}{b}\right)(z+R) + k(t-2)\left(1-\frac{\xi}{t}\right) \;\ge\; 0,
\]
since $b\ge k$, $t\ge k\ge 2$, and $\xi\le t$. As $c\le kD$, equality holds throughout: $c=kD$, $z=R=0$ (even if $t=2$, since $2-k/b\ge 1>0$), and hence there are no cut vertices of $H$ in $B$ (as each has $r_x\ge 1$), meaning $H=B$.

Now $H=B$ has exactly $t$ marks on $C$ (as $z=0$), so $\delta(H)\ge d-t$. At each of the $t$ boundaries choose distinct labels $u,v\in V(H)$. Theorem~\ref{thm:fan-path} in $H$ (or the single edge of $H$ when $b=2$, as $\delta(K_2)=1\ge d-t$) gives a $(u,v)$-path in $H$ of length at least $d-t$, so every gap on $C$ has length at least $d-t+2$. Since $k\le t\le d-\lambda+2\le D$,
\[
kD = c \;\ge\; t(d-t+2) = kD + (t-k)(D-t) \;\ge\; kD.
\]
Hence $t\in\{k,D\}$ and every gap on $C$ has length exactly $d-t+2$. If $b\ge 4$, then for the distinct labels $u,v$ at a boundary, the mean of $d_H(w)$ over $w\in V(H)\setminus\{u,v\}$ cannot exceed $d-t$ by Theorem~\ref{thm:fan-path} at $\{u,v\}$; since every vertex of $H$ has internal degree at least $d-t$, every $w\in V(H)\setminus\{u,v\}$ satisfies $d_H(w)=d-t$ and $d_C(w)=t$, seeing all $t$ marks. Choosing two such vertices of $V(H)\setminus\{u,v\}$ as distinct labels at the same boundary and repeating the argument shows that $u$ and $v$ also have internal degree $d-t$ and see all $t$ marks. For $b\in\{2,3\}$, $H=B$ is complete ($K_b$), so every gap has length at least $b+1$, forcing $d-t+2\ge b+1$ and hence $d-t=b-1=\delta(H)$, which again yields full adjacency of $V(H)$ to all $t$ marks.

Finally, since every vertex of $H$ sees every mark, any longest path of $H$ fits inside each gap of length $d-t+2$, so $d-t+1\ge p\ge \delta(H)+1=d-t+1$. Thus $p=d-t+1$, and both endpoints of a longest path in $H$ are adjacent to all of its other $p-1$ vertices. For $p\ge 3$ this closes the longest path into a $p$-cycle, which spans $H$ by connectedness of $H$ and maximality of $p$; for $p=2$ the path already spans $H$. Consequently $|H|=d-t+1$ and $\delta(H)=d-t$, so $H\cong K_{d-t+1}$ (note that since $|H|=|B|\ge k$ while $t=D$ gives $d-t+1=k-1$, this branch in fact always yields $t=k$).
\end{proof}

This settles the case $k=2$, where $d\ge 2=2k-2$ automatically. If $|H|\ge 2$, any block $B$ of $H$ has $|B|\ge 2=k$ and $\lambda(B)\ge 3>k$, so Lemma~\ref{lem:block-large-lambda} applies. If $V(H)=\{u\}$, then $d_C(u)=d=D$. The $d$ neighbors of $u$ are pairwise nonconsecutive on $C$, giving $c\ge 2d=kD$ with equality precisely when all $d$ gaps have length two ($t=D$).

Henceforth in the block reduction, when $k\ge 3$ and Lemma~\ref{lem:block-large-lambda} does not apply, every block $B$ of $H$ of order at least $k$ satisfies $\lambda(B)<k$. This yields strong edge-density and cycle-length bounds throughout $H$.

\begin{lemma}\label{lem:sparse-H}
Suppose $k\ge 3$ and every block $B$ of $H$ of order at least $k$ satisfies $\lambda(B)<k$. Then every nonempty subgraph $F\subseteq H$ satisfies
\[
2e(F) \;\le\; (k-1)(|F|-1),
\]
and every cycle in $H$ has order at most $\max\{k-1,2k-6\}$.
\end{lemma}

\begin{proof}
First let $J\subseteq H$ be any $2$-connected subgraph of order $b=|J|\ge k$, and let $B$ be the block of $H$ containing $J$ (so $|B|\ge k$ and $\lambda(B)<k$). By Menger's theorem in $B$, any two distinct vertices of $B$ can be linked by two vertex-disjoint paths in $B$ to two distinct vertices of $J$, stopping at first contact with $J$ and allowing trivial links. If $\lambda(J)\ge k$, routing through $J$ would give $\lambda(B)\ge \lambda(J)\ge k$, a contradiction. Thus $\lambda(J)\le k-1$, so $J$ contains a pair of distinct vertices whose longest connecting path in $J$ has length at most $k-3$. Applying Theorem~\ref{thm:fan-path} at this pair in $J$ yields
\[
2e(J) \;\le\; (k-3)(b-2) + 2(b-1) \;\le\; (k-1)(b-1).
\]
For any block $J$ of $F$ of order $|J|\le k-1$ (including bridges), $2e(J)\le |J|(|J|-1)\le (k-1)(|J|-1)$ holds trivially. Summing over all blocks of each connected component $F_0$ of $F$ and using the block-tree identity $\sum_{J\text{ block of }F_0}(|J|-1)=|F_0|-1$ gives $2e(F_0)\le (k-1)(|F_0|-1)$, and summing over the components of $F$ yields $2e(F)\le (k-1)(|F|-1)$.

Finally, any cycle $Q\subseteq H$ of order $s\ge k$ is $2$-connected and satisfies $\lambda(Q)=2+\lceil s/2\rceil$, so $2+\lceil s/2\rceil<k$, i.e., $\lceil s/2\rceil\le k-3$, which forces $s\le 2k-6$. Thus every cycle in $H$ has order at most $\max\{k-1,2k-6\}$.
\end{proof}

\section{Disjoint paths rooted at a longest path or cycle}\label{sec:rooted-paths}

The arguments in this section apply to any component $H$ outside a locally longest cycle $C$ and are independent of the block reduction of Section~\ref{sec:block}. We adapt Nikoghosyan's disjoint-path-family method~\cite{Nikoghosyan2009} to two types of roots in $H$: a longest path and a longest cycle. In~\cite[Theorems~1 and~2]{Nikoghosyan2009}, Nikoghosyan proved global longest-cycle bounds of the form $c\ge (p+1)(\delta-p+1)$ and $c\ge (s+1)(\delta-s+1)$ (when translated from path length to path order); working locally on $(G,C,H)$, we incorporate the cycle-order bound $s$ into the path-rooted estimate---gaining an extra $(p-s)(p-s+2)$ whenever $p>s$---and determine the extremal equality configurations in both settings.

We begin with the standard path-linked attachment inequality (see, e.g.,~\cite[Eq.~(20)]{MaNingZhao2026}).

\begin{lemma}\label{lem:attach-count}
Suppose $C$ is locally longest with respect to $H$. Let $U\subseteq V(H)$ be linked bijectively to $|U|$ distinct root vertices of a path $P$ in $H$ by pairwise vertex-disjoint paths in $H$ meeting $P$ only at their roots (allowing trivial links). If $|N_C(U)|\ge 2$, then
\[
c \;\ge\; e(U,C) + |N_C(U)|.
\]
\end{lemma}

\begin{proof}
Consider any two consecutive vertices $a,b$ of $N_C(U)$ along $C$, and let $I,J\subseteq\{1,\dots,|P|\}$ be the nonempty sets of positions along $P$ of the roots corresponding to $N_U(a)$ and $N_U(b)$, so $|I|=d_U(a)$ and $|J|=d_U(b)$. Comparing $|\max I-\min J|$ and $|\max J-\min I|$ shows that some $i\in I$ and $j\in J$ satisfy
\[
|i-j| \;\ge\; \tfrac{1}{2}\bigl(\max I - \min I + \max J - \min J\bigr) \;\ge\; \tfrac{1}{2}\bigl(|I|+|J|\bigr) - 1.
\]
When $i\neq j$, concatenating the edge from $a$ to the tip in $U$ for root $i$, its linking path to $P$, the segment of $P$ of length $|i-j|$ between positions $i$ and $j$, the linking path to the tip in $U$ for root $j$, and the edge to $b$ produces an $(a,b)$-path through $H$ of length at least $2+|i-j|\ge 1+(|I|+|J|)/2$. Coincident roots ($i=j$) are needed only when $(|I|+|J|)/2-1\le 0$ and $I=J$ is a singleton, in which case the common neighbor in $U$ gives a $2$-edge path of length $2=1+(|I|+|J|)/2$. By local maximality of $C$, each gap between consecutive vertices of $N_C(U)$ has length at least $1+(d_U(a)+d_U(b))/2$; summing around $C$ gives $c\ge |N_C(U)|+e(U,C)$.
\end{proof}

Now let the integer $s\ge 2$ be an upper bound on the order of every cycle in $H$ (taking $s\ge 2$ when $H$ is acyclic). Let $R$ be either a longest path of $H$ or a longest cycle of $H$. Choose a family $\{P_v : v\in V(R)\}$ of pairwise vertex-disjoint paths in $H$, where each $P_v$ starts at its root $v\in V(R)$ and ends at a tip $u_v\in V(H)$ (so $P_v$ meets $R$ only at $v$), according to the following rules.
\begin{enumerate}[label=\textup{(\Alph*)},nosep,topsep=4pt]
  \item Maximize the total number $\bigl|\bigcup_{v\in V(R)} V(P_v)\bigr|$ of covered vertices in $H$.
  \item Subject to~(A), minimize the number of trivial paths.
\end{enumerate}
Write $X:=\{v\in V(R) : u_v=v\}$ for the set of trivial roots and $M:=V(R)\setminus X$ for the set of nontrivial roots. For each $v\in M$, let $z_v$ denote the second vertex of $P_v$ (adjacent to $v$ along $P_v$), and put
\[
\phi_v := d_H(u_v) \quad (v\in V(R)), \qquad b_v := |N_H(z_v)\cap X| \quad (v\in M).
\]
By~(A), every $H$-neighbor of every tip $u_v$ is covered by $\bigcup_{w\in V(R)} V(P_w)$, as otherwise $P_v$ could be extended by one vertex. Moreover, for every $x\in X$, we have $N_H(x)\subseteq V(R)\cup \{z_v : v\in M\}$. Indeed, an edge from $x$ to any vertex $y\in V(P_v)\setminus\{v,z_v\}$ ($v\in M$) would allow us to detach the suffix of $P_v$ starting at $y$ and attach it to $x$, keeping $P_v$ nontrivial (as it still contains $z_v$) and preserving total vertex coverage while reducing $|X|$ by one, contrary to~(B). Partitioning $N_H(x)$ into $N_{V(R)}(x)$ and $\{z_v : v\in M,\, x\in N_H(z_v)\}$ for each $x\in X$ yields the fundamental identity
\begin{equation}\label{eq:phi-sum}
\sum_{v\in V(R)} \phi_v \;=\; \sum_{x\in X} d_{V(R)}(x) + \sum_{v\in M} (\phi_v + b_v).
\end{equation}

\begin{lemma}\label{lem:off-Pv}
If $v\in M$ and $u_v$ has a neighbor in $H-V(P_v)$, then $2\phi_v\le s$.
\end{lemma}

\begin{proof}
For each $w\in V(R)$, set $a_w:=|N_H(u_v)\cap V(P_w)|$, so $\sum_{w\in V(R)} a_w=\phi_v$. At least two roots have positive weight $a_w>0$: $v$ itself (since $v\in M$ implies $P_v$ has an edge incident to $u_v$) and at least one root $w\neq v$ by hypothesis. Each root $w$ with $a_w>0$ can be joined to $u_v$ by a path of length at least $a_w$ inside $G[V(P_w)\cup\{u_v\}]$: use $P_v$ itself for $w=v$ (which has at least $a_v+1$ vertices, hence length at least $a_v$), and for $w\neq v$ follow $P_w$ from $w$ to the last neighbor of $u_v$ along $P_w$ (at least $a_w-1$ edges) and traverse the edge to $u_v$. These routes share only their common endpoint $u_v$, and their interiors avoid $V(R)$.

Between any two roots $x,y$ with $a_x,a_y>0$ that are consecutive among the positive-weight roots along $R$, the segment of $R$ between $x$ and $y$ has length at least $a_x+a_y$, since replacing a shorter segment by the union of the $(x,u_v)$-route and the $(y,u_v)$-route would lengthen $R$. When $R$ is a cycle, summing over all cyclic gaps between consecutive positive-weight roots gives $s\ge |R|\ge 2\sum_w a_w=2\phi_v$. When $R$ is a path, summing over the intervals between the first positive-weight root and the last positive-weight root along $R$ and closing that subpath via their two routes through $u_v$ produces a cycle in $H$ of order at least $2\sum_w a_w=2\phi_v$, so again $2\phi_v\le s$.
\end{proof}

We first instantiate $R$ as a longest path of $H$, obtaining a sharp local circumference bound together with its exact equality characterization.

\begin{proposition}\label{prop:path-root}
Let $s\ge 2$ be an integer bounding the order of every cycle in $H$, and let $R=v_1\cdots v_p$ be a longest path in $H$ with $s\le p$. Then the tips of an optimal family $\{P_v:v\in V(R)\}$ satisfy
\[
u_{v_1}=v_1, \qquad d_H(v_1)\le s-1, \qquad \sum_{v\in V(R)} \phi_v \;\le\; (s-1)(2p-s) - |M|.
\]
Consequently, if $C$ is locally longest with respect to $H$ and $d=\delta_G(H)\ge s+1$, then
\begin{equation}\label{eq:path-bound}
c \;\ge\; p(d-2s+2) + d + (s-1)^2 \;=\; (p+1)(d-p+1) + (p-s)(p-s+2).
\end{equation}
Equality holds in~\eqref{eq:path-bound} if and only if $p=s$, $H\cong K_s$, and there is a set $T\subseteq V(C)$ of size $d-s+1$ such that $N_C(u)=T$ for every $u\in V(H)$ and each arc of $C$ between consecutive vertices of $T$ has length $s+1$.
\end{proposition}

\begin{proof}
Put $\omega_i:=\min\{i-1,s-1\}+\min\{p-i,s-1\}$ for $1\le i\le p$. Because every cycle in $H$ has order at most $s$, every edge with both endpoints in $V(R)$ spans at most $s-1$ index positions along $R$; hence $d_{V(R)}(v_i)\le \omega_i$ for all $i$. Since $R$ is a longest path in $H$, its endpoints $v_1$ and $v_p$ have no $H$-neighbors outside $V(R)$, forcing $u_{v_1}=v_1$, $u_{v_p}=v_p$, $v_1,v_p\in X$, and $d_H(v_1)=d_{V(R)}(v_1)\le \omega_1=s-1$.

Now take any $v=v_i\in M$ (so $1<i<p$, which ensures $\omega_i\ge \min\{s,p-1\}$). On $R$, the neighbors of $z_v$ include $v_i$, avoid both endpoints $v_1,v_p$ (else $R$ would extend), are pairwise nonconsecutive along $R$ (else $z_v$ could be inserted into $R$), and have extreme indices differing by at most $s-2$ (else $z_v$ together with the subpath of $R$ between those extreme neighbors would form a cycle of order greater than $s$). Since $v_i\in M$ is not in $X$, counting nonconsecutive positions in an interval of index span at most $\min\{s-2,p-3\}$ gives
\[
b_v + 1 \;\le\; \min\bigl\{\lfloor s/2\rfloor,\; \lfloor(p-1)/2\rfloor\bigr\}.
\]
If $\phi_v\le s/2$, then $\phi_v\le \lfloor s/2\rfloor$ and therefore $\phi_v+b_v\le \min\{s-1,p-2\}<\omega_i$ (using $\lfloor s/2\rfloor+\lfloor(s-1)/2\rfloor=s-1$ when $p=s$). Otherwise $\phi_v>s/2$, so all $H$-neighbors of $u_v$ lie on $P_v$ by Lemma~\ref{lem:off-Pv}. The earliest neighbor of $u_v$ on $P_v$ gives a cycle of order at least $\phi_v+1$, so $\phi_v\le s-1$. Moreover, $\len(P_v)\ge \phi_v$, and replacing either the prefix $v_1\cdots v_i$ or the suffix $v_i\cdots v_p$ of $R$ by $P_v$ cannot exceed length $p-1$, whence $\phi_v\le \min\{i-1,p-i,s-1\}\le \omega_i/2$. As $b_v\le \lfloor s/2\rfloor-1<s/2<\phi_v$, we again obtain $\phi_v+b_v<2\phi_v\le \omega_i$. Thus $\phi_v+b_v\le \omega_i-1$ for every $v=v_i\in M$. Substituting these bounds into~\eqref{eq:phi-sum} and using $\sum_{i=1}^p \omega_i=(s-1)(2p-s)$ yields $\sum_{v\in V(R)}\phi_v\le (s-1)(2p-s)-|M|$.

Next assume $d\ge s+1$, and set $a:=d-s+1\ge 2$. The tip set $U=\{u_v:v\in V(R)\}$ sends at least $pd-(s-1)(2p-s)+|M|$ edges to $C$, while $v_1\in U$ alone sees at least $d-d_H(v_1)\ge d-(s-1)=a\ge 2$ marks on $C$. Lemma~\ref{lem:attach-count} now gives
\[
c \;\ge\; e(U,C) + |N_C(U)| \;\ge\; pd - (s-1)(2p-s) + |M| + a \;=\; p(d-2s+2) + d + (s-1)^2 + |M|.
\]

If equality holds in~\eqref{eq:path-bound}, then $M=\varnothing$ (so $U=V(R)$) and $|T|=a$ for $T:=N_C(U)$. Both endpoints $v_1$ and $v_p$ have internal degree at most $s-1$ in $H$, so each sends at least $a$ edges to $C$ and thus sees all $a$ vertices of $T$. Routing through $R$ from $v_1$ to $v_p$ between any two consecutive vertices of $T$ shows that each of the $a$ arcs of $C$ has length at least $p+1$, so $c\ge (p+1)a$. However, $(p+1)a$ exceeds the right-hand side of~\eqref{eq:path-bound} by $(p-s)(s-1)\ge 0$. Hence $p=s$ and every arc between consecutive vertices of $T$ has length $s+1$. Maximal coverage with $M=\varnothing$ in the connected graph $H$ forces $V(H)=V(R)$, and $\delta(H)\ge d-|T|=d-a=s-1$ gives $H\cong K_s$ and $N_C(u)=T$ for every $u\in V(H)$. Conversely, this configuration makes $C$ locally longest with respect to $H$ (every path through $K_s$ has length at most $s+1$) and gives $c=(d-s+1)(s+1)$, attaining~\eqref{eq:path-bound}.
\end{proof}

\medskip

Now let $R=Q$ be a longest cycle of $H$, of order $s\ge3$. We impose one further rule on the family $\{P_v:v\in V(Q)\}$.
\begin{enumerate}[label=\textup{(\Alph*)},nosep,start=3,topsep=4pt]
  \item Subject to~(A) and~(B), minimize $\sum_{v\in V(Q)} \phi_v$.
\end{enumerate}
Call a root $v\in M$ \emph{large} if $\phi_v>s/2$. For every large root $v$, Lemma~\ref{lem:off-Pv} implies that $N_H(u_v)\subseteq V(P_v)$, and the earliest neighbor of $u_v$ on $P_v$ closes a cycle of order at least $\phi_v+1$, so $\phi_v\le s-1$.

\begin{lemma}\label{lem:cycle-root}
Let $Q$ be a longest cycle of $H$, of order $s\ge 3$, and choose $\{P_v:v\in V(Q)\}$ satisfying rules~\textup{(A)}--\textup{(C)}.
\begin{enumerate}[label=\textup{(\roman*)},nosep,topsep=4pt]
  \item If at most one root on $Q$ is large, then $\sum_{v\in V(Q)} \phi_v \le s(s-1)$.
  \item For every large root $v\in M$ (regardless of how many large roots exist), let $W_v$ consist of the last $\min\{s,|P_v|\}$ vertices of $P_v$. Then there exists a subset $A_v\subseteq W_v\setminus\{v\}$ with $s/2<|A_v|\le s-1$ such that $N_H(u)\subseteq W_v$ and $d_H(u)\le |A_v|$ for all $u\in A_v$.
\end{enumerate}
\end{lemma}

\begin{proof}
(i) For each $w\in M$, set $Y_w:=\{w\}\cup (N_H(z_w)\cap X)\subseteq V(Q)$, so $|Y_w|=b_w+1$. No two vertices of $Y_w$ are consecutive on $Q$, as replacing the edge between them by the $2$-path through $z_w$ would yield a cycle of order $s+1$. Hence $b_w+1\le \lfloor s/2\rfloor$, i.e., $b_w\le \lfloor s/2\rfloor-1$, and every root $w$ that is not large contributes at most $s-1$ to~\eqref{eq:phi-sum} (since $d_{V(Q)}(x)\le s-1$ for $x\in X$, and $\phi_w+b_w\le 2\lfloor s/2\rfloor-1\le s-1$ for non-large $w\in M$). This already gives the bound when no root is large.

Suppose now that $v\in M$ is the unique large root on $Q$. Since $\phi_v\le s-1$, its contribution $\phi_v+b_v$ exceeds $s-1$ by at most $b:=b_v$ (and we are done if $b=0$, so assume $b\ge 1$). Fix a cyclic orientation of $Q$, and let $Y_v^+$ be the set of $b+1$ immediate successors of $Y_v$ on $Q$. Observe that $Y_v^+$ is an independent set in $H$: an edge in $H$ between two distinct successors $x^+,y^+\in Y_v^+$, combined with the two segments of $Q-\{xx^+,yy^+\}$ and the $2$-path $x z_v y$, would form a cycle of order $s+1$ in $H$. If $Y_v^+$ meets $X$ at some vertex $x^*$, then $x^*$ is nonadjacent to the other $b$ vertices of $Y_v^+\subseteq V(Q)$, so $d_{V(Q)}(x^*)\le (s-1)-b$, saving at least $b$ in~\eqref{eq:phi-sum} as required.

Otherwise, since $v\in Y_v$ and no two vertices of $Y_v$ are consecutive on $Q$, we have $v\notin Y_v^+$ and hence all $b+1$ vertices of $Y_v^+$ belong to $M\setminus\{v\}$ (so none of them is large). Among all $w\in Y_v^+$, at most one can contribute $s-1$ to~\eqref{eq:phi-sum}: indeed, $\phi_w+b_w=s-1$ for a non-large $w\in M$ requires $s$ to be even, $\phi_w=s/2$, and $Y_w$ to have size $s/2$, meaning that $Y_w$ is an entire parity class of $Q$. Because $Y_w\cap M=\{w\}$, this parity class must be the one avoiding $v$, and $w$ must be its unique member lying in $M$. Consequently, at least $b$ vertices of $Y_v^+$ contribute at most $s-2$ each, again saving at least $b$ in~\eqref{eq:phi-sum}.

\smallskip
(ii) Take any large root $v\in M$. Keep the initial prefix of $P_v$ up to the first vertex $w_0$ of $W_v$ fixed (with $w_0=v$ when $|P_v|\le s$), leave all other paths $P_{v'}$ ($v'\neq v$) unchanged, and consider all ways to reorder $W_v$ along a spanning path of $H[W_v]$ starting at $w_0$. Let $A_v$ be the set of all possible tips (final vertices) of such reordered paths. Since $A_v$ excludes the fixed start vertex $w_0$ of $W_v$ (and $v\notin W_v\setminus\{w_0\}$), we have $A_v\subseteq W_v\setminus\{v\}$ and $|A_v|\le |W_v|-1\le s-1$.

Every such reordering preserves the covered vertex set and the trivial-root set $X$---that is, optimality under~(A) and~(B)---while rule~(C) is used solely to ensure that the new tip $u\in A_v$ cannot have smaller internal degree than $u_v$, so $d_H(u)\ge \phi_v>s/2$. Because~(A) and~(B) remain satisfied, Lemma~\ref{lem:off-Pv} applies to the reordered family with tip $u$ and shows that all $H$-neighbors of $u$ lie on that reordered path $P'_v$; moreover, when $|P'_v|>s$ (so $|W_v|=s$), $u$ cannot have any neighbor on $P'_v$ prior to $W_v$, as that would close a cycle along $P'_v$ of order greater than $s$. Hence $N_H(u)\subseteq W_v$ for every $u\in A_v$. Now, on the spanning path of $W_v$ from $w_0$ to $u$, every neighbor of $u$ in $H$ lies in $W_v\setminus\{u\}$, so reversing the suffix after that neighbor stays within $W_v$ and makes its successor along the path a valid tip in $A_v$ (including $u$ itself for the predecessor of $u$). These $d_H(u)$ distinct successors all belong to $A_v$, giving $|A_v|\ge d_H(u)>s/2$.
\end{proof}

\begin{corollary}\label{cor:cycle-bound}
If $C$ is locally longest with respect to $H$, $Q$ is a longest cycle in $H$ of order $s\ge 3$, and $d=\delta_G(H)\ge s+1$, then
\[
c \;\ge\; (s+1)(d-s+1).
\]
Equality forces $H\cong K_s$ with a common set of $d-s+1$ attachments on $C$ dividing $C$ into arcs of equal length $s+1$.
\end{corollary}

\begin{proof}
Write $a:=d-s+1\ge 2$. If two distinct roots $v,w$ on $Q$ are large, then joining $P_v$ and $P_w$ via a segment of $Q$ between $v$ and $w$ produces a path in $H$ containing the disjoint sets $A_v$ and $A_w$ of Lemma~\ref{lem:cycle-root}(ii). Since $|A_v\cup A_w|\ge 2(\lfloor s/2\rfloor+1)\ge s+1$ and every $u\in A_v\cup A_w$ sends at least $d-(s-1)=a\ge 2$ edges to $C$, Lemma~\ref{lem:attach-count} (with trivial links to this path) yields $c\ge (s+1)a+a=(s+2)a>(s+1)a$.

Otherwise at most one root on $Q$ is large, so the $s$ tips $U=\{u_v:v\in V(Q)\}$ satisfy $e(U,C)\ge sd-s(s-1)=sa$ by Lemma~\ref{lem:cycle-root}(i). Deleting one edge of $Q$ opens $Q$ into an $s$-vertex path to which $U$ is linked by $\{P_v:v\in V(Q)\}$. Since $|N_C(U)|\ge e(U,C)/s\ge a\ge 2$, Lemma~\ref{lem:attach-count} gives
\[
c \;\ge\; e(U,C) + |N_C(U)| \;\ge\; sa + a \;=\; (s+1)a.
\]
Equality forces $e(U,C)=sa$ and $|N_C(U)|=a$, so every tip in $U$ is adjacent to all $a$ marks of $N_C(U)$. For any two roots $v,w$ that are adjacent on $Q$, routing between consecutive marks via $P_v$, the longer arc of $Q$ (length $s-1$), and $P_w$ shows that every gap on $C$ has length at least $s+1+\len(P_v)+\len(P_w)$. As the $a$ gaps sum to $(s+1)a$, all paths $P_v$ are trivial and all gaps have equal length $s+1$. Maximal coverage in the connected graph $H$ implies $V(H)=V(Q)$, and $d_H(v)\ge d-a=s-1$ for all $v\in V(Q)$ yields $H\cong K_s$.
\end{proof}

\section{Proof of the local Jung theorem}\label{sec:proof-local}

To combine with Corollary~\ref{cor:cycle-bound} when the longest cycle in $H$ has order $s\ge k$, we establish one further estimate for a cycle-rooted family of disjoint paths. Its proof uses only the unrestricted block runs of Section~\ref{sec:block} together with the number of tips adjacent to the initial mark of each cyclic gap on $C$.

\begin{lemma}\label{lem:long-cycle-second}
Let $(G,C,H)$ be a $k$-triple and $Q$ a cycle in $H$ of order $s\ge k$. For any pairwise vertex-disjoint paths in $H$ rooted at all $s$ vertices of $Q$, with tip set $U$, we have
\[
c \;\ge\; k\left(\frac{s}{2}+1\right) + \frac{1}{2}e(U,C).
\]
\end{lemma}

\begin{proof}
Apply the unrestricted labeling and run decomposition of Section~\ref{sec:block} to the unique block $B$ of $H$ containing $Q$. Since $|B|\ge s\ge k$, there are $t\ge k$ runs and $z$ discarded marks. Observe that any mark carrying a singleton label set sees at most one tip in $U$: indeed, the last vertices in $B$ along the $s$ disjoint paths $\{P_w:w\in V(Q)\}$ are pairwise distinct vertices of $B$, and each tip $u_w$ adjacent to a mark lies in the group of that last vertex and hence supplies it as a label to the mark.

Consider first any of the $t$ boundary gaps along $C$, going from the final mark $x$ of one run to the initial mark $y$ of the next run, and put $a:=d_U(x)$. Using distinct labels at $x$ and $y$, two vertex-disjoint links in $B$ to $Q$ given by Menger's theorem (stopped at first contact with $Q$), and the longer arc of $Q$ shows that this boundary gap has length at least $s/2+2$; thus for $a\le 1$ its length is already at least $s/2+1+a/2$.

If $a\ge 2$, go from $y$ into $H$ along a path to its first contact with $\bigcup_{w\in V(Q)} V(P_w)$, say on $P_{w_0}$, and follow $P_{w_0}$ back to its root $w_0\in V(Q)$. Among the $a$ roots on $Q$ whose tips in $U$ are adjacent to $x$, at least $a-1\ge 1$ are distinct from $w_0$; choose one, say $w_1\neq w_0$, at minimum circular distance $r\ge 1$ along $Q$ from $w_0$. On an $s$-cycle there are $s-(2r-1)=s-2r+1$ vertices at circular distance at least $r$ from $w_0$, so $a-1\le s-2r+1$, i.e., $r\le (s+2-a)/2$. Routing from $x$ through $u_{w_1}$ and $P_{w_1}$ to $w_1$, then along the longer arc of $Q$ of length $s-r$ to $w_0$, and finally along the $(w_0,y)$-route to $y$ yields a simple $(x,y)$-path through $H$ of length at least
\[
s - r + 2 \;\ge\; \frac{s}{2} + 1 + \frac{a}{2}.
\]

Each of the remaining $z$ gaps lies inside a single-label run of size at least two, so it has length at least two while its initial mark carries a singleton label set and thus sees at most one tip ($d_U\le 1$, so $2\ge \frac{3}{2}+\frac{1}{2}d_U$). Summing over all $t+z$ gaps around $C$ gives
\[
c \;\ge\; t\left(\frac{s}{2}+1\right) + \frac{1}{2}e(U,C) + \frac{3}{2}z \;\ge\; k\left(\frac{s}{2}+1\right) + \frac{1}{2}e(U,C). \qedhere
\]
\end{proof}

We are now ready to complete the proof of Theorem~\ref{thm:local-jung}.

\begin{proof}[Proof of Theorem~\ref{thm:local-jung}]
First assume the normalized bound $d\ge 2k-2$ (so $D=d-k+2\ge k$), and suppose $c\le kD$. Section~\ref{sec:block} settles $k=2$ and the case of Lemma~\ref{lem:block-large-lambda}. We may therefore assume that $k\ge 3$ and that every block $B$ of $H$ of order at least $k$ satisfies $\lambda(B)<k$, so Lemma~\ref{lem:sparse-H} applies. Let $s$ denote the maximum order of a cycle in $H$, setting $s=2$ when $H$ is a tree.

\medskip
\noindent\textbf{Case 1: $s<k$.}
Here $2\le s\le k-1\le p$ and $d\ge 2k-2\ge 2s\ge s+2>s+1$. Equation~\eqref{eq:path-bound} of Proposition~\ref{prop:path-root} gives
\[
c - kD \;\ge\; \bigl(p(d-2s+2)+d+(s-1)^2\bigr) - k(d-k+2)
\;=\; (p-k+1)(d-2s+2) + (k-s)^2 - 1 \;\ge\; 0,
\]
since $p\ge k-1$, $d-2s+2\ge (2k-2)-2(k-1)+2=2>0$, and $k-s\ge 1$. Because $c\le kD$, equality must hold throughout, forcing $p=s=k-1$ and equality in~\eqref{eq:path-bound}. Proposition~\ref{prop:path-root} then gives $H\cong K_{k-1}$ with all vertices of $H$ sharing the same $d-(k-1)+1=D$ neighbors on $C$ dividing $C$ into equal arcs of length $k=d-D+2$, which is precisely the claimed extremal configuration with $t=D$.

\medskip
\noindent\textbf{Case 2: $s\ge k$.}
By Lemma~\ref{lem:sparse-H}, $k\le s\le 2k-6$ (which in particular requires $k\ge 6$), so $a:=d-s+1\ge (2k-2)-(2k-6)+1=5$. Choose a longest cycle $Q$ of $H$ (of order $s$) and an optimal family $\{P_v:v\in V(Q)\}$ satisfying rules~(A)--(C) of Section~\ref{sec:rooted-paths}.

We first verify that every large root $v$ on $Q$ satisfies $2e(A_v,C)>kD$, where $A_v\subseteq W_v\setminus\{v\}$ is given by Lemma~\ref{lem:cycle-root}(ii) and $h:=|A_v|>s/2\ge k/2$. If $h\le k-2$, then every $u\in A_v$ has $d_H(u)\le h\le k-2$ and hence $d_C(u)\ge d-h\ge D$, while $2h>s\ge k$, giving $2e(A_v,C)\ge 2hD>kD$. Otherwise $h\ge k-1$. Since $N_H(u)\subseteq W_v$ for every $u\in A_v$ by Lemma~\ref{lem:cycle-root}(ii), edges of $H$ within $A_v$ are counted twice in $\sum_{u\in A_v} d_H(u)$ whereas edges between $A_v$ and $W_v\setminus A_v$ are counted once; applying Lemma~\ref{lem:sparse-H} to $H[A_v]$ and $H[W_v]$ (recall $|W_v|\le s$) yields
\[
\sum_{u\in A_v} d_H(u) \;\le\; e(H[A_v]) + e(H[W_v]) \;\le\; \frac{k-1}{2}(h-1) + \frac{k-1}{2}(s-1) \;=\; \frac{k-1}{2}(h+s-2).
\]
Using $d_G(u)\ge d=D+k-2$ for all $u\in A_v$, together with $k\ge 6$, $h\ge k-1$, $s\le 2k-6$, and $D\ge k$, it follows that
\begin{align*}
2e(A_v,C) &= 2\sum_{u\in A_v} d_G(u) - 2\sum_{u\in A_v} d_H(u)
\;\ge\; 2hd - 2\sum_{u\in A_v} d_H(u) \\
&\ge\; 2hD + (k-3)h - (k-1)(s-2) \\
&\ge\; 2(k-1)D + (k-3)(k-1) - (k-1)(2k-8)
\;=\; (k-1)(2D-k+5) \;>\; kD,
\end{align*}
since $(k-1)(2D-k+5)-kD=(k-2)D-(k-1)(k-5)\ge (k-2)k-(k^2-6k+5)=4k-5>0$. If two distinct roots $v,w$ on $Q$ were large, then $A_v\cup A_w$ would lie on a single path in $H$ as in Corollary~\ref{cor:cycle-bound}, with $e(A_v\cup A_w,C)=e(A_v,C)+e(A_w,C)>kD$ and $|N_C(A_v\cup A_w)|\ge a\ge 5$, contradicting Lemma~\ref{lem:attach-count} and $c\le kD$.

Consequently, at most one root on $Q$ is large, so the tip set $U$ sends $e(U,C)\ge sd-s(s-1)=sa$ edges to $C$ by Lemma~\ref{lem:cycle-root}(i). Applying both Corollary~\ref{cor:cycle-bound} and Lemma~\ref{lem:long-cycle-second} to this same cycle $Q$ and path family, and writing $D=d-k+2=s+a-k+1$, we obtain
\[
c - kD \;\ge\; \max\Bigl\{ (s-k+1)(a-k),\; \left(k-\frac{s}{2}\right)(k-a) \Bigr\}.
\]
Since $k\le s\le 2k-6$, both coefficients $s-k+1\ge 1$ and $k-s/2\ge 3$ are strictly positive. Thus $c\le kD$ forces $a=k$ and equality $c=(s+1)a$ in Corollary~\ref{cor:cycle-bound}. By Corollary~\ref{cor:cycle-bound}, however, equality forces $H\cong K_s$, a single block of order $s\ge k$ with $\lambda(H)=s+1>k$, contradicting our block-reduction hypothesis. This completes the proof in the normalized range $d\ge 2k-2$.

\medskip
\noindent\textbf{The low-degree range $k\le d<2k-2$.}
Set $r:=\lfloor(d+2)/2\rfloor$. Since $3\le k\le d\le 2k-3$, we have $2\le r<k$ and $d\ge 2r-2$, while $(G,C,H)$ is also an $r$-triple with $p\ge k-1\ge r>r-1$. Applying the normalized theorem to this $r$-triple yields
\[
c \;\ge\; r(d-r+2) \;=\; \left\lfloor \frac{(d+2)^2}{4} \right\rfloor \;\ge\; k(d-k+2) \;=\; kD.
\]
Equality in the first inequality would require either $H\cong K_{r-1}$ (contradicting $p\ge k-1\ge r$) or $|N_C(H)|=r$ marks on $C$ (contradicting the $k$-fan condition, which implies $|N_C(H)|\ge k>r$). Hence $c>kD$ throughout $k\le d<2k-2$. Conversely, the two configurations in Theorem~\ref{thm:local-jung} satisfy $c=kD$ by summing the $t$ equal gaps of length $d-t+2$.
\end{proof}

\section{Residual paths, Voss's conjecture, and average degrees}\label{sec:applications}

In this section we apply Theorem~\ref{thm:local-jung} and the run framework of Section~\ref{sec:block} to prove Theorems~\ref{thm:global-bondy}, \ref{thm:voss}, and~\ref{thm:fan-avg}, as well as Proposition~\ref{prop:large-tree}.

\subsection{Exact residual path bounds and large connected components}\label{subsec:bondy-proof}

Following Ma, Ning, and Zhao~\cite[Proposition~7.3]{MaNingZhao2026}, we apply Theorem~\ref{thm:local-jung} twice, starting with the smallest positive integer $m$ for which $n\le F_d(m)$. This choice yields the sharp bound for each admissible pair $(n,d)$.

\begin{proof}[Proof of Theorem~\ref{thm:global-bondy}]
Recall that $F_d(x)=(x+1)d-x(x-1)=-x^2+(d+1)x+d$. Because $1\le k\le d<n$ and $n\le F_d(k)=F_d(d-k+1)$, the quadratic $n-F_d(x)=x^2-(d+1)x+(n-d)$ is positive at $x=0$ and nonpositive at $x=k$ and $x=d-k+1$. Its two roots are therefore real and strictly positive, and rounding the smaller root $\frac{1}{2}\bigl(d+1-\sqrt{(d+3)^2-4(n+2)}\bigr)$ up to an integer gives $m:=b+1$, the least positive integer satisfying $n\le F_d(m)$. In particular, $1\le m\le \min\{k,d-k+1\}$ (so $0\le b\le \min\{k-1,d-k\}$) and $2m\le k+(d-k+1)=d+1$.

First suppose $m=1$, or equivalently $b=0$. Then $n\le F_d(1)=2d$. In the global setting, Dirac's theorem~\cite{Dirac1952} gives a Hamilton cycle without any additional connectivity assumption. In the local setting, a $k$-triple with $k\ge2$ and $\delta_G(H)\ge d$ would also be a $2$-triple. As $p(H)\ge1$, Theorem~\ref{thm:local-jung} would give $n>|C|\ge2d\ge n$, a contradiction.

Suppose $m\ge2$. It suffices to show that $p(H)\le m-1$ for every $m$-triple $(G,C,H)$ with $|G|=n$ and $\delta_G(H)\ge d$. Indeed, in the local setting we may retain $m\le k$ paths from each $k$-fan. In the global setting we may assume that a longest cycle $C$ leaves at least one vertex outside it. Since $|C|\ge\delta(G)+1\ge d+1>m$ and $\kappa(G)\ge m$, the fan lemma gives an $m$-triple for each component $H$ of $G-V(C)$.

Suppose to the contrary that $p(H)\ge m$ (so $|H|\ge m$). Applying Theorem~\ref{thm:local-jung} to the $m$-triple $(G,C,H)$ gives $c\ge m(d-m+2)$, whence $|H|\le n-c\le F_d(m)-m(d-m+2)=d-m$. Consequently, every vertex $u\in V(H)$ has
\[
d_C(u) \;\ge\; d - (|H|-1) \;\ge\; m+1.
\]
The edges from each $u\in V(H)$ to $C$ now give an $(m+1)$-fan. Since $p(H)\ge m$, a second application of Theorem~\ref{thm:local-jung}, this time with $m+1$ in place of $m$, gives $c\ge(m+1)(d-m+1)$. It follows that $n\ge c+|H|\ge (m+1)(d-m+1)+m=F_d(m)+1$, a contradiction.

For~(i), if $b=0$, add a vertex with exactly $d$ neighbors to $K_{n-1}$. The resulting graph $G^*$ has $\kappa(G^*)=\delta(G^*)=d\ge k$ and is Hamiltonian by Dirac's theorem. Now let $b\ge1$. Since $m=b+1$ is minimal, $L:=n-F_d(b)-1\ge0$. Put $a=d-b+1$ and let
\[
G^* := K_a \vee \bigl( a K_b \sqcup K_{b+L} \bigr).
\]
Then $|G^*|=a+ab+b+L=n$, $\delta(G^*)=a+b-1=d$ and $\kappa(G^*)=a$. Since $F_d(k)-F_d(b)=(k-b)(a-k)>0$ and $k>b$, we have $a\ge k+1$. Any cycle meeting the central $K_a$ visits at most $a$ of the $a+1$ outer cliques and thus omits at least $b$ vertices. A cycle avoiding $K_a$ has order at most $b+L<n-b$. Traversing all outer cliques except one $K_b$ through the central clique gives a cycle of length $n-b$. Thus every longest cycle $C$ leaves exactly one copy of $K_b$. This also gives equality in the local bound, since every vertex of the omitted clique is adjacent to all $a$ central vertices on $C$.

For~(ii), let $(n,d)$ be admissible with $b\ge1$ and retain $a$ and $L$ as above. Interchanging the roles of $a$ and $b$ gives the graph
\[
G^- := K_b \vee \bigl( b K_a \sqcup K_{a+L} \bigr).
\]
For $L=0$, compare the construction in~\cite[Section~5]{Nikoghosyan2023}. We have $|G^-|=b+(b+1)a+L=n$, $\delta(G^-)=a+b-1=d$ and $\kappa(G^-)=b$. Since $2(b+1)=2m\le d+1$, we have $a\ge b+2$. Any cycle meeting the central $K_b$ misses at least one outer clique and hence at least $a$ vertices. A cycle avoiding $K_b$ has order at most $a+L<n-a$. Traversing the $b$ largest outer cliques in full through $K_b$ gives a cycle of length $n-a$. When $b=1$, we simply close a spanning path of $K_{a+L}$ through the central vertex. Thus every longest cycle $C$ leaves a single $K_a$, giving $p(G^--V(C))=a>b$.

For $b\ge2$, this example also shows that the local fan requirement of $b+1$ paths cannot be reduced to $b$. Indeed, the omitted clique $H$ has exactly the $b$ central vertices as neighbors on $C$. Each vertex of $H$ is adjacent to all of them, so $(G^-,C,H)$ is a $b$-triple with $\delta_{G^-}(H)=d$ and $p(H)>b$.
\end{proof}

\begin{proposition}\label{prop:large-tree}
For every $k\ge 4$ and every $h\ge k$, there exists a graph $G$ on $n=F_{\delta(G)}(k)$ vertices with $\kappa(G)=\delta(G)-1\ge k$ that admits a longest cycle $C$ whose residual graph $G-V(C)$ is a single tree $T$ of order $h$ with $p(T)=k-1$.
\end{proposition}

\begin{proof}
Fix $k\ge 4$ and $h\ge k$. Attach $h-k+2\ge 2$ leaves to one endpoint of a path on $k-2\ge 2$ vertices to form a tree $T$ of order $h$; since $k\ge 4$, a longest path in $T$ runs from one of the attached leaves to the opposite end of the $(k-2)$-vertex path and thus has order $p(T)=k-1$ (paths using two leaves have order $3\le k-1$). Set $t:=h+k^2-2k-1>k$ and
\[
G := K_t \vee \bigl( t K_{k-1} \sqcup T \bigr).
\]
Then $\kappa(G)=t\ge k$, $\delta(G)=t+1$ (attained at the leaves of $T$), and $|G|=t+t(k-1)+h=kt+h=(k+1)(t+1)-k(k-1)=F_{\delta(G)}(k)$. Any cycle meeting the central clique $K_t$ traverses at most $t$ maximal outside paths, each of order at most $\max\{k-1,p(T)\}=k-1$, and thus has length at most $t+t(k-1)=tk$, whereas any cycle avoiding $K_t$ lies in a single $K_{k-1}$ and has order at most $k-1<tk$. Traversing all $t$ copies of $K_{k-1}$ through $K_t$ produces a cycle $C$ of length $tk$, which is therefore a longest cycle of $G$ and satisfies $G-V(C)=T$.
\end{proof}

\subsection{Complete resolution of Voss's conjecture}\label{subsec:voss-proof}

\begin{proof}[Proof of Theorem~\ref{thm:voss}]
Let $G$ be a $k$-connected graph with $\delta(G)\ge r\ge 2k$, and let $C$ be a longest cycle of $G$ such that $G-V(C)$ has a component $H$ of order $|H|\ge k-1$. Whenever $p(H)\ge k-1$, Corollary~\ref{thm:global-jung} immediately gives $|C|\ge k(\delta(G)-k+2)\ge k(r-k+2)$. This settles $2\le k\le4$, since $k-1\le3$ and $H$ is connected of order at least $k-1$.

Let $k=5$. We may assume $p(H)\le3$. Since $|H|\ge4$, the component $H$ is a star with at least three leaves. Indeed, every vertex outside a longest three-vertex path must attach directly to its center, and no two leaves can be adjacent. Choose two leaves $u,v$ and list $X=N_C(u)\cup N_C(v)$ in cyclic order on $C$. We have $d_C(u),d_C(v)\ge r-1$. For consecutive vertices $x,y$ of $X$, the gap from $x$ to $y$ has length at least $2d_{\{u,v\}}(x)$. If $x$ sees just one of the two leaves, any $(x,y)$-path through $H$ has length at least two. If $x$ sees both leaves, we may enter $H$ at one leaf, pass through the center and leave through the other leaf to reach $y$. This gives a path of length four. Summing over all gaps gives
\[
|C| \;\ge\; 2\bigl(d_C(u)+d_C(v)\bigr) \;\ge\; 4(r-1) \;\ge\; 5(r-3) \;=\; k(r-k+2)
\qquad\text{for } r\in\{10,11\},
\]
since $5(r-3)-4(r-1)=r-11\le 0$ for $r\le 11$.

For all remaining pairs---namely $k=5$ with $r\ge 12$, and every $k\ge 6$ with $r\ge 2k$---we adapt and generalize the star-and-triangle join construction of~\cite[Theorem~7.2]{MaNingZhao2026} by taking
\[
G := K_{r-1} \vee \bigl( K_{1,k-2} \sqcup (r-1)K_3 \bigr).
\]
Since $r\ge 2k\ge 10$ and $k-2\ge 3$, $G$ has connectivity $\kappa(G)=r-1\ge 2k-1>k$ and minimum degree $\delta(G)=(r-1)+1=r$ (attained at the leaves of $K_{1,k-2}$). Because every path in $K_{1,k-2}$ and in $K_3$ has order at most three, a cycle meeting $K_{r-1}$ uses at most $r-1$ outside segments of order at most three and hence has length at most $4(r-1)$; traversing $K_{r-1}$ and all $r-1$ triangles attains length $4(r-1)$ and leaves the star $K_{1,k-2}$ of order $k-1$. The deficit below Voss's bound is
\[
k(r-k+2) - 4(r-1) \;=\; (k-4)r - k^2 + 2k + 4,
\]
which equals $r-11\ge 1>0$ for $k=5,r\ge 12$, and is at least $(k-4)(2k)-k^2+2k+4=k(k-6)+4\ge 4>0$ for all $k\ge 6$ and $r\ge 2k$.
\end{proof}

\subsection{Unrestricted average-degree bound for \texorpdfstring{$2$}{2}-connected components}\label{subsec:fan-proof}

\begin{proof}[Proof of Theorem~\ref{thm:fan-avg}]
Since $H$ is $2$-connected and $\alpha=2e(H)/|H|\ge k-2$, we have $b:=|H|\ge \max\{3,k-1\}$. Apply the unrestricted run construction of Section~\ref{sec:block} directly to the single block $B=H$ (so each mark $a\in N_C(H)$ has label set $N_H(a)$). Let $T$ be the set of run representatives, with $t:=|T|$, $z:=|N_C(H)|-t$ discarded marks, and $\xi:=e(H,T)/b$. By Menger's theorem (the separator argument of Section~\ref{sec:block}), there is a matching of size $\min\{b,k\}$ between $V(H)$ and $N_C(H)$, so $t\ge \min\{b,k\}\ge 2$. Every discarded mark belongs to a single-label run and therefore has exactly one neighbor in $H$, so $e(H,C)=e(H,T)+z$ and hence $r=\alpha+\xi+z/b$.

Because $H$ is $2$-connected and consecutive representatives in $T$ admit distinct neighbors in $H$, the proof of~\eqref{eq:fan-sum} applies verbatim to $B=H$ (noting that $L_i\ge 4\ge 3$, while each boundary arc on $C$ has length at least $L_i$) and yields $\sum_{i=1}^t L_i\ge t\alpha+2\xi$. Together with the $z$ internal gaps of length at least two, local maximality of $C$ gives $c\ge t\alpha+2\xi+2z$. Subtracting $k(r-k+2)=k(\alpha+\xi+z/b-k+2)$ yields
\[
c - k(r-k+2) \;\ge\; (t-k)(\alpha-k+2) + (k-2)(t-\xi) + \left(2-\frac{k}{b}\right)z \;\ge\; 0.
\]
Indeed, $k\ge 2$, $\xi\le t$, and $2-k/b>0$ (as $b\ge 3$ and $b\ge k-1$, so $k/b\le 4/3<2$); moreover, if $b\ge k$ then $t\ge k$ and $\alpha\ge k-2$, whereas if $b=k-1$ then $k-2\le \alpha\le b-1=k-2$ forces $\alpha-k+2=0$. This removes the side restriction on $r$ in~\cite[Theorem~7.1]{MaNingZhao2026}.
\end{proof}

\section{Degree sums, longest-path triples, and Nikoghosyan's variants}\label{sec:deg-sums}

Throughout this section, for a graph $G$ we write $\delta=\delta(G)$, $\kappa=\kappa(G)$, $c=c(G)$ for the circumference, and $\sigma_j=\sigma_j(G)$ for the minimum degree sum of an independent $j$-set (with $\sigma_j=+\infty$ if none exists).

\subsection{An independent triple with a minimum-degree vertex}\label{subsec:sigma3-proof}

\begin{proof}[Proof of Theorem~\ref{thm:sigma3}]
Let $G$ be a non-Hamiltonian $2$-connected graph and $P$ any given longest path of $G$. Consider the family $\mathcal{P}$ of all paths on $V(P)$ obtainable from $P$ by a finite sequence of endpoint P\'osa rotations (reversing a suffix after an internal neighbor of the last vertex) and whole-path reversals. Every member of $\mathcal{P}$ spans $V(P)$ and is therefore a longest path of $G$. For any path in $\mathcal{P}$ from $x$ to $y$, its endpoints $x$ and $y$ are nonadjacent in $G$, since closing $V(P)$ into a cycle would either yield a Hamilton cycle (if $V(P)=V(G)$) or allow an extension via connectedness of $G$ (if $V(P)\neq V(G)$). Moreover, all neighbors of $y$ in $G$ lie on $V(P)$, and on a fixed $(x,y)$-path in $\mathcal{P}$, the successor along the path of every neighbor of $y$ can be made the last vertex of a path in $\mathcal{P}$ starting at $x$ by reversing the suffix after that neighbor. Writing $E_x$ for the set of all last vertices of paths in $\mathcal{P}$ with first vertex $x$, it follows in particular that $|E_x|\ge d_G(y)$ for every $y\in E_x$ (and by whole-path reversal, $y\in E_x$ if and only if $x\in E_y$).

\begin{claim}\label{clm:suffix}
For every first vertex $x$ of a path in $\mathcal{P}$ and every $y\in E_x$, one has $E_x \not\subseteq N_G[y]$.
\end{claim}

\begin{proof}
Suppose to the contrary that $E_x\subseteq S:=N_G[y]$ for some $y\in E_x$, and fix an $(x,y)$-path $Q\in\mathcal{P}$. Along $Q$, every vertex of $S\setminus\{y\}=N_G(y)$ has its immediate successor in $E_x\subseteq S$, which implies that $S$ forms a contiguous suffix of $Q$. Let $a$ be the first vertex of this suffix $S$ along $Q$, and let $z$ be the immediate predecessor of $a$ on $Q$, which exists because $x\notin N_G[y]=S$ by nonadjacency of endpoints. Note also that $|S|=d_G(y)+1\ge \delta+1\ge 3$, so $S\setminus\{a\}\neq\varnothing$.

Every vertex $u\in S\setminus\{a\}$ is the successor on $Q$ of a neighbor of $y$ in $S\setminus\{y\}$, so $u$ can be made the last vertex of a path $Q_u\in\mathcal{P}$ from $x$ by a single suffix reversal inside $S$ that preserves both the prefix up to $a$ (including $z$ immediately before $a$) and the suffix vertex set $S$. Being an endpoint of a longest path in $G$, $u$ has no neighbors in $V(G)\setminus V(P)$, and $u$ cannot have any neighbor on $Q_u$ prior to $z$ either, as reversing after such a neighbor would place a vertex of $V(P)\setminus S$ into $E_x$, contradicting $E_x\subseteq S$. Thus no vertex of $S\setminus\{a\}$ has any neighbor in $G$ outside $S$ other than possibly $z$.

Because $G$ is $2$-connected and $x\in V(G)\setminus S$, the vertex $a$ cannot be a cut vertex separating $S\setminus\{a\}$ from $x$; hence some vertex $u^*\in S\setminus\{a\}$ must be adjacent to $z$. Consider the path $Q_{u^*}\in\mathcal{P}$ ending at $u^*$. Since $u^*$ is adjacent to $z$ while the endpoints $x$ and $u^*$ of $Q_{u^*}$ are nonadjacent, we have $z\neq x$. Reversing the suffix $S$ of $Q_{u^*}$ after $z$ now makes $a$ the last vertex of a path in $\mathcal{P}$ from $x$ with the same prefix up to $z$ and suffix set $S$. By the same endpoint and reversal rules, $a$ too has no neighbor in $G$ outside $S$ other than possibly $z$. Consequently, no vertex of $S$ has a neighbor in $V(G)\setminus S$ other than $z$; since $z\neq x$ and $x\notin S$, this makes $z$ a cut vertex of $G$ separating $S$ from $x$, contradicting the $2$-connectedness of $G$.
\end{proof}

We now construct the desired independent triple $\{v,x,y\}$. If some vertex $v$ of minimum degree $\delta$ in $G$ occurs as an endpoint of a path in $\mathcal{P}$, reverse the path if necessary so that $v\in E_x$ for its opposite endpoint $x$ (note $x\notin N_G[v]$), and choose $y\in E_x\setminus N_G[v]$ via Claim~\ref{clm:suffix}. Otherwise, choose any minimum-degree vertex $v$ of $G$; then every endpoint $w$ of any path in $\mathcal{P}$ satisfies $w\neq v$ and $d_G(w)\ge \delta+1$. Starting from the given path $P\in\mathcal{P}$ with endpoints $x_0,y_0$, we have $|E_{x_0}|\ge d_G(y_0)\ge \delta+1>|N_G(v)|$ with $v\notin E_{x_0}$, allowing us to choose $x\in E_{x_0}\setminus N_G[v]$; reversing that $(x_0,x)$-path puts $x_0\in E_x$, so $|E_x|\ge d_G(x_0)\ge \delta+1$ with $v\notin E_x$, allowing us to choose $y\in E_x\setminus N_G[v]$. In both cases, there is an $(x,y)$-path in $\mathcal{P}$ (so $x$ and $y$ are distinct and nonadjacent) with $x,y\notin N_G[v]$, making $\{v,x,y\}$ an independent triple. By Bondy's longest-path lemma~\cite{Bondy1971} (see also~\cite[Lemma~1]{Ning2013}), every longest path in a non-Hamiltonian $2$-connected graph has endpoint degree sum $d_G(x)+d_G(y)\le c$, whence
\[
\sigma_3 \;\le\; d_G(x) + d_G(y) + d_G(v) \;\le\; c + \delta.
\]

For sharpness, given any $\delta\ge 2$ and $c\ge 2\delta$, take $G=K_2\vee (2K_{\delta-1}\sqcup K_{c-\delta-1})$ (noting $c-\delta-1\ge \delta-1\ge 1$). Then $G$ is $2$-connected and non-Hamiltonian with minimum degree $\delta$; a cycle can traverse the two largest outer cliques through $K_2$ (attaining length $2+(\delta-1)+(c-\delta-1)=c$) but cannot meet all three, while every independent triple avoids $K_2$ and picks one vertex from each outer clique, giving $\sigma_3=\delta+\delta+(c-\delta)=c+\delta$.

Finally, to see that the minimum-degree vertex cannot always be prescribed in advance, take $K_{3,3}$ with bipartition $(A,B)$ and join two vertices of $B$ to every vertex of a disjoint $K_4$. The resulting $10$-vertex graph is $2$-connected and has a spanning path starting in $K_4$ and alternating through $B$ and $A$. Every spanning path must have at least one endpoint in $A$: otherwise all three vertices of $A$ would be internal to the path, and their six incident path edges would exhaust all six available path incidences at the three vertices of $B$, leaving no edge to reach $K_4$. The identical degree-two count at $B$ excludes a Hamilton cycle. Yet the third vertex of $B$ has minimum degree $3$ and is adjacent to every vertex of $A$, so it cannot form an independent triple with the two endpoints of any longest path.
\end{proof}

\subsection{Classification of Nikoghosyan's ten degree-sum variants}\label{subsec:niko}

We use the convention of Nikoghosyan~\cite[Sections~1 and~3]{Nikoghosyan2023} that $K_1$ and $K_2$ are generalized cycles of orders one and two. Let $1\le\lambda\le\delta(G)$, let $C$ be a longest generalized cycle of $G$ and put $c=|C|$. Let $q$ denote the maximum order of a generalized cycle in $G-V(C)$, with $q=0$ when $V(C)=V(G)$. The same classification holds if $q$ is replaced throughout by $p(G-V(C))$.

Table~\ref{tab:niko} gives the hypotheses and conclusion of each variant, together with the range of $\lambda$ for which the implication holds for every graph satisfying the hypotheses.

\begin{table}[htbp]
\centering
\caption{Exact classification of the ten degree-sum variants of Nikoghosyan~\cite{Nikoghosyan2023}.}\label{tab:niko}
\medskip
{\small
\renewcommand{\arraystretch}{1.24}
\setlength{\tabcolsep}{4.5pt}
\begin{tabular}{ccccc}
\toprule
\textbf{Variant} & \textbf{Lower bound on $\kappa$} & \textbf{Additional hypothesis} & \textbf{Conclusion} & \textbf{Exact validity} \\
\midrule
1 & $\lambda$ & $\sigma_{\lambda+1}\ge n+\lambda(\lambda-1)$ & $q\le \delta-\lambda$ & $\lambda\le 2$ \\
2 & $\delta-\lambda+1$ & $\sigma_{\lambda+1}\ge n+\lambda(\lambda-1)$ & $q\le \lambda-1$ & $\lambda=1$ \\
3 & $\delta-\lambda+1$ & $\sigma_{\lambda+1}\ge n+\lambda(\lambda-1)$ & $q\le \delta-\lambda$ & $\lambda=1$ \\
4 & $\delta-\lambda+1$ & $\sigma_{\lambda+1}\ge n+\lambda(\lambda-1)$ & $q\le \min\{\lambda-1,\delta-\lambda\}$ & $\lambda=1$ \\
5 & $\min\{\lambda,\delta-\lambda+1\}$ & $\sigma_{\lambda+1}\ge n+\lambda(\lambda-1)$ & $q\le \delta-\lambda$ & $\lambda=1$ \\
\midrule
6 & $\lambda$ & $q\ge \delta-\lambda+1$ & $c\ge \sigma_\lambda-\lambda(\lambda-2)$ & $\lambda\le 3$ \\
7 & $\delta-\lambda+2$ & $q\ge \lambda-1$ & $c\ge \sigma_\lambda-\lambda(\lambda-2)$ & $\lambda\le 3$ \\
8 & $\delta-\lambda+2$ & $q\ge \delta-\lambda+1$ & $c\ge \sigma_\lambda-\lambda(\lambda-2)$ & $\lambda\le 3$ \\
9 & $\delta-\lambda+2$ & $q\ge \min\{\lambda-1,\delta-\lambda+1\}$ & $c\ge \sigma_\lambda-\lambda(\lambda-2)$ & $\lambda\le 3$ \\
10 & $\min\{\lambda,\delta-\lambda+2\}$ & $q\ge \delta-\lambda+1$ & $c\ge \sigma_\lambda-\lambda(\lambda-2)$ & $\lambda\le 3$ \\
\bottomrule
\end{tabular}}
\end{table}

\begin{proof}[Proof of Theorem~\ref{thm:niko-ten}]
Observe first that for any residual graph $F=G-V(C)$, $q=0$ if and only if $p(F)=0$ ($F=\varnothing$), $q=1$ if and only if $p(F)=1$ ($F$ is nonempty and edgeless), and $q\ge 2$ if and only if $p(F)\ge 2$ ($F$ contains an edge).

First let $\lambda=1$. For $G=K_2$ we have $c=2$ and $q=0$, so every applicable conclusion holds. Suppose $n\ge3$. In Variants~1--5 the hypothesis $\sigma_2\ge n$ implies $q=0$ by Ore's theorem~\cite{Ore1960}. For Variants~6--10 it suffices to prove $c\ge\delta+1=\sigma_1+1$. If $\delta=1$, any edge is a generalized cycle of order two. If $\delta\ge2$, all neighbors of an endpoint of a longest path lie on that path. Joining the endpoint to its farthest neighbor along the path gives a cycle of order at least $\delta+1$.

For $\lambda\ge 2$, we have $\delta\ge 2$, so $G$ contains an ordinary cycle of order at least $\delta+1\ge 3$. In Variant~1 at $\lambda=2$ ($\kappa\ge 2$ and $\sigma_3\ge n+2$), Bondy's dominating-cycle theorem~\cite{Bondy1980} (see also~\cite{BBVL1989}) yields $q\le 1$ (and $p(G-V(C))\le 1$), which satisfies $q\le \delta-2$ whenever $\delta\ge 3$; when $\delta=2$, Theorem~\ref{thm:sigma3} forces $G$ to be Hamiltonian ($q=0$), since $n+2\le \sigma_3\le c+2$ cannot hold in a non-Hamiltonian $2$-connected graph.

In Variants~6--10 with $\lambda=2$, the hypotheses require $\kappa\ge 2$ and $q\ge 1$, so $G$ is $2$-connected and non-Hamiltonian, and Bondy's longest-path lemma~\cite{Bondy1971,Ning2013} gives $c\ge \sigma_2=\sigma_2-2(2-2)$. In Variants~6--10 with $\lambda=3$ and $\delta=3$, all five rows require $\kappa\ge 2$ and $q\ge 1$, so $G$ is again $2$-connected and non-Hamiltonian, and Theorem~\ref{thm:sigma3} yields $c\ge \sigma_3-\delta=\sigma_3-3$. With $\lambda=3$ and $\delta\ge 4$, all five rows require $\kappa\ge \min\{3,\delta-1\}=3$ and $q\ge \min\{2,\delta-2\}=2$, meaning that $G$ is $3$-connected and $G-V(C)$ contains at least one edge ($C$ is nondominating); by Fraisse and Jung~\cite{FraisseJung1989} (see also Ozeki and Yamashita~\cite{OY2012}), every $3$-connected graph with a nondominating longest cycle satisfies $c\ge \sigma_3-3$.

\medskip
\noindent\emph{Counterexamples for Variants~2--5 ($\lambda\ge 2$) and Variants~7--10 ($\lambda\ge 4$).}
For each integer $r\ge 1$, set $M:=2r+2$ and define
\[
G_r := K_r \vee \Bigl( K_{r+1} \sqcup (r-1)K_M \sqcup \bigl(K_M \vee \overline{K}_{r+2}\bigr) \Bigr).
\]
Then $\kappa(G_r)=r$, $\delta(G_r)=2r$ (attained on $K_{r+1}$), and $n=|G_r|=r+(r+1)+(r-1)(2r+2)+(3r+4)=2r^2+5r+3$. All $r+1$ components of $G_r-V(K_r)$ are traceable (as $M\ge r+2$ allows the $r+2$ independent vertices of $\overline{K}_{r+2}$ to be interleaved with vertices of $K_M$), and $K_{r+1}$ is uniquely the smallest among them. Any cycle meeting $K_r$ visits at most $r$ outside components, while $K_r$ can be used to traverse the $r$ largest components in full (for $r=1$, close the spanning path of $K_4\vee \overline{K}_3$ through the central vertex). Hence $c(G_r)=n-(r+1)=2r^2+4r+2$, and every longest cycle omits precisely $K_{r+1}$, giving $q=p(G_r-V(C))=r+1$.

Any independent $(r+2)$-set in $G_r$ avoids both the central $K_r$ and the clique $K_M$ inside $K_M\vee \overline{K}_{r+2}$, since picking a vertex from the latter would leave at most $r$ other outside components and thus allow at most $r+1$ independent vertices in total. Taking one vertex from $K_{r+1}$ (degree $2r$), one from each of the $r-1$ separate copies of $K_M$ (degree $3r+1$), and two from $\overline{K}_{r+2}$ (degree $3r+2$) selects the smallest degrees available and yields
\[
\sigma_{r+2}(G_r) \;=\; 2r + (r-1)(3r+1) + 2(3r+2) \;=\; 3(r+1)^2.
\]
Setting $\lambda=r+1$ (for any $r\ge 1$, covering all $\lambda\ge 2$) gives $\lambda\le 2r=\delta$, $\kappa=r=\delta-\lambda+1=\min\{\lambda,\delta-\lambda+1\}$, and $\sigma_{\lambda+1}=3(r+1)^2=n+\lambda(\lambda-1)$, yet $q=r+1>\lambda-1>\delta-\lambda$, refuting Variants~2--5 for every $\lambda\ge 2$. Setting instead $\lambda=r+2$ with $r\ge 2$ (covering all $\lambda\ge 4$, with $\lambda\le 2r=\delta$) gives $\kappa=r=\delta-\lambda+2=\min\{\lambda,\delta-\lambda+2\}$, $q=r+1=\lambda-1\ge \delta-\lambda+1$, and $\sigma_\lambda-\lambda(\lambda-2)=3(r+1)^2-r(r+2)=2r^2+4r+3=c(G_r)+1>c(G_r)$, refuting Variants~7--10 for every $\lambda\ge 4$.

\medskip
\noindent\emph{Counterexamples for Variant~1 ($\lambda\ge 3$) and Variant~6 ($\lambda\ge 4$).}
For $\lambda\ge 3$ and $\ell\ge \lambda+1$, join $S=K_\ell$ completely to $\ell$ independent vertices and to a disjoint triangle $u_1 u_2 v_0$, and then delete all but $\lambda-2$ of the edges between $v_0$ and $S$. The resulting graph $G$ has order $n=2\ell+3$ and $\kappa=\delta=\lambda$ (indeed, $d_G(v_0)=\lambda$, and after fewer than $\lambda$ vertex deletions a nonempty clique survives in $S$ keeping all remaining vertices other than $v_0$ in one component, while a surviving $v_0$ retains at least one neighbor among $S\cup\{u_1,u_2\}$). Removing $S$ leaves $\ell+1$ components ($\ell$ singletons and the triangle), of which at most $\ell$ can be visited by any cycle. Traversing the triangle along $u_1 v_0 u_2$ together with $\ell-1$ singletons through $S$ gives $c=2\ell+2$; visiting all $\ell$ singletons would exclude the entire triangle (giving length at most $2\ell$), so every longest cycle misses exactly one singleton and has $q=p(G-V(C))=1$.

For $3\le j\le \ell+1$, every vertex of $S$ has at most one nonneighbor in $G$ (namely $v_0$) and therefore cannot belong to an independent $j$-set, while at most one vertex can be chosen from the triangle $\{u_1,u_2,v_0\}$. Using $v_0$ (degree $\lambda$) and $j-1$ singletons (each of degree $\ell$) attains the minimum degree sum $\sigma_j=\lambda+(j-1)\ell$. Consequently:
\begin{itemize}[nosep,topsep=4pt]
  \item For Variant~1 ($\lambda\ge 3$), taking $j=\lambda+1$ gives $\sigma_{\lambda+1}-\bigl(n+\lambda(\lambda-1)\bigr)=(\lambda-2)(\ell-\lambda)-3\ge 0$ whenever $(\lambda-2)(\ell-\lambda)\ge 3$ (e.g., $\ell=\lambda+3$), whereas $q=1>0=\delta-\lambda$.
  \item For Variant~6 ($\lambda\ge 4$), taking $j=\lambda$ gives $q=1=\delta-\lambda+1$ and $\bigl(\sigma_\lambda-\lambda(\lambda-2)\bigr)-c=(\lambda-3)(\ell-\lambda)-2>0$ whenever $(\lambda-3)(\ell-\lambda)>2$ (e.g., $\ell=\lambda+3$).
\end{itemize}
Thus Variant~1 fails for every $\lambda\ge 3$ and Variant~6 fails for every $\lambda\ge 4$.
\end{proof}

\section*{Declaration on the use of generative AI}
AI tools were used to assist in discussing proof strategies, checking proofs, and polishing the exposition of this paper. The authors have carefully reviewed all outputs from these tools and take full responsibility for the mathematical content of the manuscript.


\begin{thebibliography}{99}

\bibitem{BBVL1989}
D.~Bauer, H.~J.~Broersma, H.~J.~Veldman, and R.~Li, A generalization of a result of H\"aggkvist and Nicoghossian, \emph{J. Combin. Theory Ser. B} \textbf{47} (1989), no.~2, 237--243.

\bibitem{BKMS2008}
D.~Bauer, N.~Kahl, L.~McGuire, and E.~Schmeichel, \href{https://combinatorialpress.com/ars-articles/volume-086-ars-articles/long-cycles-in-2-connected-triangle-free-graphs/}{Long cycles in $2$-connected triangle-free graphs}, \emph{Ars Combin.} \textbf{86} (2008), 295--304.

\bibitem{Bondy1971}
J.~A.~Bondy, Large cycles in graphs, \emph{Discrete Math.} \textbf{1} (1971), 121--132.

\bibitem{Bondy1980}
J.~A.~Bondy, \emph{Longest paths and cycles in graphs of high degree}, Research Report CORR 80--16, University of Waterloo, Waterloo, Ontario, 1980.

\bibitem{Dirac1952}
G.~A.~Dirac, Some theorems on abstract graphs, \emph{Proc. London Math. Soc. (3)} \textbf{2} (1952), 69--81.

\bibitem{Fan1990}
G.~Fan, Long cycles and the codiameter of a graph.~I, \emph{J. Combin. Theory Ser. B} \textbf{49} (1990), no.~2, 151--180.

\bibitem{FraisseJung1989}
P.~Fraisse and H.~A.~Jung, Longest cycles and independent sets in $k$-connected graphs, in \emph{Recent Studies in Graph Theory} (V.~R.~Kulli, ed.), Vishwa Internat. Publ., Gulbarga, 1989, pp.~114--139.

\bibitem{Gould2014}
R.~J.~Gould, Recent advances on the Hamiltonian problem: Survey~III, \emph{Graphs Combin.} \textbf{30} (2014), no.~1, 1--46.

\bibitem{Jung1990}
H.~A.~Jung, Long cycles in graphs with moderate connectivity, in \emph{Topics in Combinatorics and Graph Theory} (R.~Bodendiek and R.~Henn, eds.), Physica-Verlag, Heidelberg, 1990, pp.~765--778.

\bibitem{Jung2001}
H.~A.~Jung, \href{https://doi.org/10.1007/3-540-45506-X_5}{Degree bounds for long paths and cycles in $k$-connected graphs}, in \emph{Computational Discrete Mathematics} (H.~Alt, ed.), Lecture Notes in Comput. Sci. \textbf{2122}, Springer, Berlin, 2001, pp.~56--60.

\bibitem{KO2014}
D.~K\"uhn and D.~Osthus, Hamilton cycles in graphs and hypergraphs: an extremal perspective, in \emph{Proceedings of the International Congress of Mathematicians 2014} (Seoul), Vol.~4, 2014, pp.~381--406.

\bibitem{Li2013}
H.~Li, Generalizations of Dirac's theorem in Hamiltonian graph theory---a survey, \emph{Discrete Math.} \textbf{313} (2013), no.~19, 2034--2053.

\bibitem{MaNingZhao2026}
J.~Ma, B.~Ning, and Z.~Zhao, Longest cycles and Dirac-type results in highly connected graphs, \emph{Int. Math. Res. Not. IMRN} \textbf{2026} (2026), rnag249, \href{https://doi.org/10.1093/imrn/rnag249}{doi:10.1093/imrn/rnag249}.

\bibitem{Mazur2026}
L.~Mazur, \emph{A formalized proof of Bondy's minimum-degree longest-cycle conjecture}, ProofAtlas, August~16, 2026, \href{https://www.proofatlas.ai/research/bondy-longest-cycle-proof/}{proofatlas.ai/research/bondy-longest-cycle-proof}.

\bibitem{Nagayama2003}
T.~Nagayama, On a conjecture of Fan concerning average degrees and long cycles, \emph{SUT J. Math.} \textbf{39} (2003), no.~2, 225--250.

\bibitem{NashWilliams1971}
C.~St.~J.~A.~Nash-Williams, Edge-disjoint Hamiltonian circuits in graphs with vertices of large valency, in \emph{Studies in Pure Mathematics} (L.~Mirsky, ed.), Academic Press, London--New York, 1971, pp.~157--183.

\bibitem{Nikoghosyan2009}
Zh.~G.~Nikoghosyan, On longest cycle $C$ of a graph $G$ via structures of $G-C$, preprint (2009), \href{https://arxiv.org/abs/0905.1394}{arXiv:0905.1394}.

\bibitem{Nikoghosyan2023}
Zh.~G.~Nikoghosyan, Large cycles in graphs around conjectures of Bondy and Jung---modifications and sharpness, preprint (2023), \href{https://arxiv.org/abs/2305.02332v2}{arXiv:2305.02332v2}.

\bibitem{Ning2013}
B.~Ning, A long cycle theorem involving Fan-type degree condition and neighborhood intersection, \emph{Appl. Math. E-Notes} \textbf{13} (2013), 208--211.

\bibitem{Ore1960}
O.~Ore, Note on Hamilton circuits, \emph{Amer. Math. Monthly} \textbf{67} (1960), no.~1, 55.

\bibitem{OTY2009}
K.~Ozeki, M.~Tsugaki, and T.~Yamashita, On relative length of longest paths and cycles, \emph{J. Graph Theory} \textbf{62} (2009), no.~3, 279--291.

\bibitem{OY2012}
K.~Ozeki and T.~Yamashita, Length of longest cycles in a graph whose relative length is at least two, \emph{Graphs Combin.} \textbf{28} (2012), no.~6, 859--868.

\bibitem{Veldman1983}
H.~J.~Veldman, Existence of $D_\lambda$-cycles and $D_\lambda$-paths, \emph{Discrete Math.} \textbf{44} (1983), no.~3, 309--316.

\bibitem{Voss1991}
H.-J.~Voss, \emph{Cycles and Bridges in Graphs}, Mathematics and its Applications (East European Series) \textbf{49}, Kluwer Academic Publishers, Dordrecht, 1991.

\bibitem{VumarJung2005}
E.~Vumar and H.~A.~Jung, \href{https://doi.org/10.1016/j.disc.2005.03.025}{Some degree bounds for the circumference of graphs}, \emph{Discrete Math.} \textbf{299} (2005), no.~1--3, 311--334.

\bibitem{Zhang1988}
C.~Zhang, Hamilton cycles in claw-free graphs, \emph{J. Graph Theory} \textbf{12} (1988), no.~2, 209--216.

\end{thebibliography}
\end{document}